\documentclass[11pt]{article}
\usepackage{amsmath,amssymb,cite,indentfirst,tikz}
\usetikzlibrary{arrows.meta,shapes.geometric}
\usepackage[hidelinks,bookmarksnumbered,pdfpagemode=UseOutlines]{hyperref}
\usepackage{bookmark}
\allowdisplaybreaks

\newtheorem{theo}{Theorem}[section]
\newtheorem{lem}[theo]{Lemma}
\newtheorem{prop}[theo]{Proposition}
\newtheorem{prob}[theo]{Problem}
\newtheorem{conj}[theo]{Conjecture}

\def\qed{\hfill \rule{4pt}{7pt}}
\def\pf{\noindent {\it Proof.} }

\begin{document}

\title{On four problems concerning generalized saturation numbers}
\author{Qing Cui$^1$\footnote{E-mail:
cui@nuaa.edu.cn.}\, and\, Shengjin Ji$^2$\footnote{E-mail:
jishengjin@sdut.edu.cn.}\\
\\
$^1$School of Mathematics\\
Nanjing University of Aeronautics and Astronautics\\
Nanjing 210016, P.R. China\\
\\
$^2$School of Mathematics and Statistics\\
Shandong University of Technology\\
Zibo 255049, P.R. China}
\date{}

\maketitle

\bookmark[level=1,page=1]{Abstract}
\begin{abstract}
Given a graph $F$ with at least one edge, a graph $G$ is $F$-saturated
if it contains no copy of $F$ but the addition of any missing edge to $G$ creates one.
For a graph $H$, the generalized saturation number $\operatorname{sat}(n,H,F)$
is the minimum number of copies of $H$ in an $F$-saturated graph of order $n$.
For fixed integers $s>r\ge3$ and all sufficiently large $n$,
Chakraborti and Loh [European J. Combin. 90 (2020) 103185]
determined $\operatorname{sat}(n,K_r,K_s)$ and characterized the unique extremal graph.
They further asked for the second smallest number of copies of $K_r$
in a $K_s$-saturated graph of order $n$.
In this paper, we answer their question for all sufficiently large $n$
by showing that this number is
$\operatorname{sat}(n,K_r,K_s)+(n-s-1)\binom{s-3}{r-2}$,
and characterize all graphs attaining this value.
Chakraborti and Loh also asked whether $\operatorname{sat}(n,K_r,F)/n$
converges as $n\to\infty$ for every fixed graph $F$ and every integer $r\ge2$.
Lu, Pan and Zhang recently gave a negative answer for $r=2$.
Inspired by their construction, we show that for each integer $r_0\ge3$
there exists a single graph $F$ for which this ratio fails to converge
for every $3\le r\le r_0$.
For each such $r$, we determine the limit inferior of this ratio
and identify the unique residue class modulo $37$ along which it is attained.
Finally, we prove that $\operatorname{sat}(n,K_3,C_4)=\operatorname{sat}(n,C_4,C_6)=0$
for all sufficiently large $n$, answering two questions of
Kritschgau et al. [J.~Graph Theory 94 (2020) 320--348]
in the negative.
\end{abstract}

\hspace{10pt}{\bf Keywords:} generalized saturation, saturation ratios, polarity graphs

\hspace{10pt}{\bf Mathematics Subject Classification:} 05C35, 05C30, 05B25

\newpage

\section{Introduction}

All graphs considered here are finite, undirected and simple.
For a graph $G$, we denote its vertex set, edge set and order by $V(G)$, $E(G)$ and $|V(G)|$, respectively.
We write $K_s$, $\overline K_s$ and $C_s$ for the complete graph, the edgeless graph and the cycle of order $s$, respectively.
The star $K_{1,b}$ consists of one vertex joined to $b$ pairwise nonadjacent vertices.
A set of pairwise adjacent vertices is a \emph{clique}, and a set of pairwise nonadjacent vertices is \emph{independent}.
We identify a clique with its vertex set. An $r$-clique has $r$ vertices.
A triangle is a copy of $K_3$, and a vertex is \emph{isolated} if it has no neighbors.
For $v\in V(G)$, let $N_G(v)$ be the set of neighbors of $v$ and let $d_G(v)=|N_G(v)|$.
We write $\delta(G)$ for the minimum degree of $G$ and $G\cong H$ if $G$ and $H$ are isomorphic.
The \emph{girth} of a graph containing a cycle is the length of a shortest cycle.

A copy of $H$ in $G$ is a subgraph isomorphic to $H$, not necessarily induced.
Let $\mathcal N_H(G)$ denote the number of such copies. A graph is \emph{$H$-free} if it contains no copy of $H$.
For two distinct nonadjacent vertices $x,y$ of $G$, we call $xy$ a \emph{nonedge} and denote by $G+xy$
the graph obtained from $G$ by adding $xy$.
For a graph $F$ with at least one edge, a graph $G$ is \emph{$F$-saturated} if it is $F$-free but $G+xy$ contains a copy of $F$ for each nonedge $xy$.
The \emph{join} $G\vee H$ of two vertex-disjoint graphs $G,H$ is obtained from their union
by adding all edges between $V(G)$ and $V(H)$. We say that two disjoint vertex sets form a \emph{complete join} if every vertex of one is adjacent to every vertex of the other.

The classical saturation number $\operatorname{sat}(n,F)$ is the minimum number of edges in an $n$-vertex $F$-saturated graph.
Erd\H{o}s, Hajnal and Moon~\cite{EHM64} proved that, for $n\ge s\ge3$, the unique $K_s$-saturated graph of order $n$ attaining this minimum is
$J_{n,s}=K_{s-2}\vee\overline K_{n-s+2}$.
For a survey of saturation numbers, see Currie et al.~\cite{CFFS21}.
Motivated by the generalized Tur\'an problem of Alon and Shikhelman~\cite{AS16}, Kritschgau et al.~\cite{KMTT20} replaced the number of edges by the number of copies of a prescribed graph $H$.
The \emph{generalized saturation number} is
\begin{align}
 \operatorname{sat}(n,H,F)=\min\{\mathcal N_H(G): |V(G)|=n \text{ and } G \text{ is } F\text{-saturated}\}. \notag
\end{align}
Thus $\operatorname{sat}(n,K_2,F)=\operatorname{sat}(n,F)$.
For functions $u,v$ of $n$ with $v$ eventually positive, we write $u=O(v)$ if $|u|/v$ is bounded and $u=o(v)$ if $u/v\to0$ as $n\to\infty$.
We use $\log$ for the natural logarithm and $\lfloor x\rfloor$ and $\lceil x\rceil$ for the floor and ceiling of $x$.
In asymptotic estimates for $\operatorname{sat}(n,H,F)$ the graphs $H$ and $F$ are fixed.
We study four problems concerning these numbers: the second smallest clique count in a $K_s$-saturated graph,
the convergence of $\operatorname{sat}(n,K_r,F)/n$, and the vanishing of $\operatorname{sat}(n,K_3,C_4)$ and $\operatorname{sat}(n,C_4,C_6)$.

First consider $H=K_r$ and $F=K_s$, where $s>r\ge3$.
Every $r$-clique of $J_{n,s}$ either lies in its clique part or contains exactly one vertex of its independent part. Hence
\begin{align}
 f_{r,s}(n):=\mathcal N_{K_r}(J_{n,s})=\binom{s-2}{r}+(n-s+2)\binom{s-2}{r-1}. \label{eqn1}
\end{align}
For a nonnegative integer $a$ we take $\binom{a}{b}=0$ if $b>a$.
For a finite set $A$, $\binom{A}{b}$ denotes the family of its $b$-element subsets.
Kritschgau et al.~\cite{KMTT20} proved that $\operatorname{sat}(n,K_3,K_4)=n-2$ for $n\ge7$, with equality only for $J_{n,4}$, and conjectured that $J_{n,s}$ gives the minimum for all fixed $s>r\ge3$ and all sufficiently large $n$.
Chakraborti and Loh~\cite{CL20} proved this conjecture and established the following stronger result.

\begin{theo}\label{theo1.1}\textup{(Chakraborti and Loh~\cite{CL20})}
Let $s>r\ge3$ be fixed. There exists $c_{r,s}>0$ such that, for all sufficiently large $n$,
$\operatorname{sat}(n,K_r,K_s)=f_{r,s}(n)$, and every $n$-vertex $K_s$-saturated graph $G$ with
$\mathcal N_{K_r}(G)\le f_{r,s}(n)+c_{r,s}n$ is isomorphic to $J_{n,s}$.
\end{theo}

Theorem~\ref{theo1.1} leaves a gap of linear order above the minimum, but does not determine the first attainable value beyond this gap.
In~\cite{CL20}, Chakraborti and Loh further asked the following question.

\begin{prob}\label{prob1.2}
For $s>r\ge3$, what is the second smallest number of copies of $K_r$ in an $n$-vertex $K_s$-saturated graph?
\end{prob}

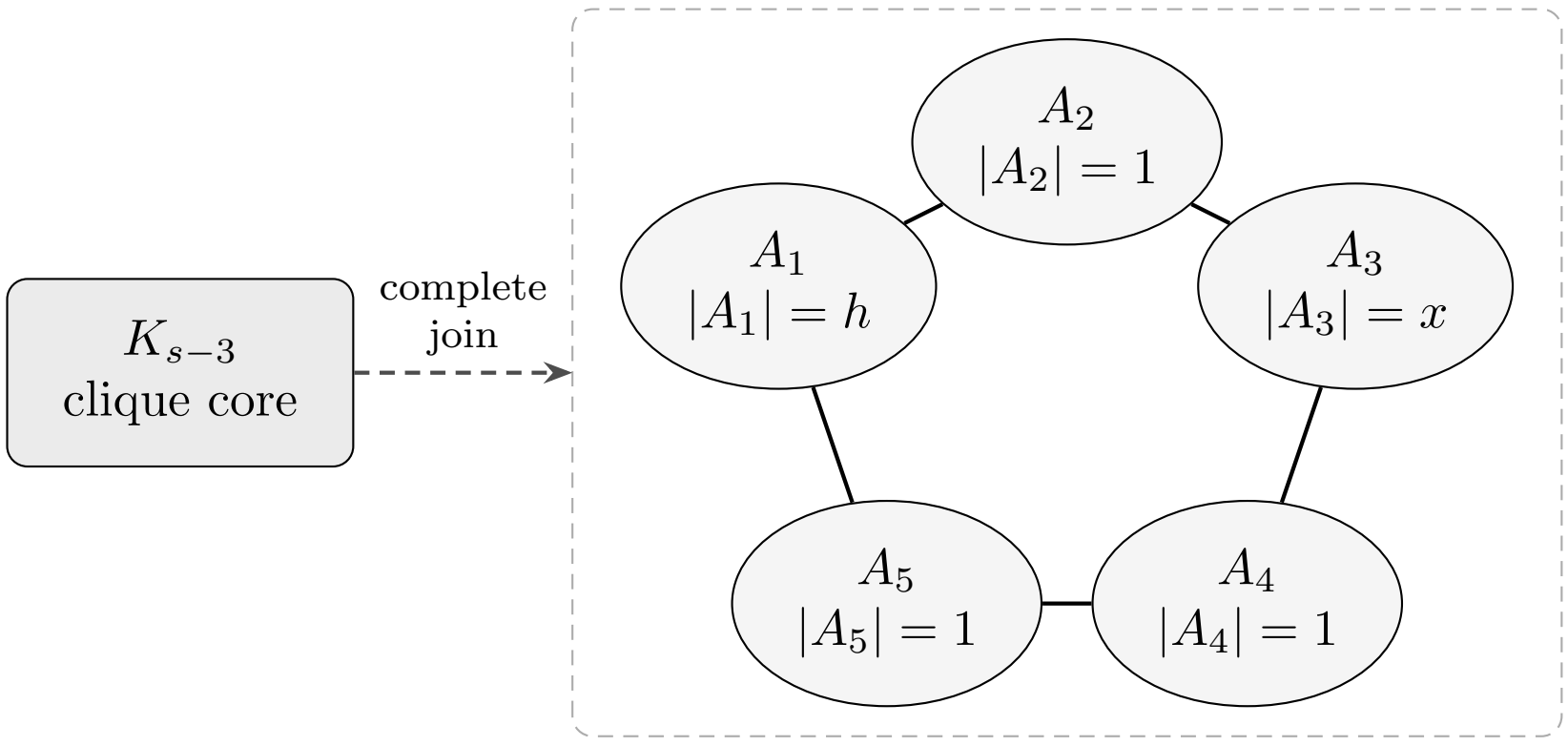
\begin{figure}[!htb]
\centering
\begin{tikzpicture}[
  part/.style={ellipse,draw=black,fill=black!4,minimum width=19mm,
               minimum height=10mm,align=center,font=\small},
  core/.style={rounded corners,draw=black,fill=black!8,
               minimum width=24mm,minimum height=13mm,align=center,font=\small},
  cyc/.style={thick},
  joinarrow/.style={-{Stealth[length=2mm]},thick,densely dashed,black!70}
]
  \node[part] (A1) at (0,1.55) {$A_1$\\$|A_1|=h$};
  \node[part] (A2) at (2.0,2.55) {$A_2$\\$|A_2|=1$};
  \node[part] (A3) at (4.0,1.55) {$A_3$\\$|A_3|=x$};
  \node[part] (A4) at (3.25,-0.65) {$A_4$\\$|A_4|=1$};
  \node[part] (A5) at (0.75,-0.65) {$A_5$\\$|A_5|=1$};
  \draw[cyc] (A1)--(A2)--(A3)--(A4)--(A5)--(A1);
  \draw[densely dashed,rounded corners,gray!65]
       (-1.43,-1.57) rectangle (5.43,3.47);
  \node[core] (K) at (-4.15,0.95) {$K_{s-3}$\\clique core};
  \draw[joinarrow] (K.east)--node[pos=.50,above=2pt,fill=white,text=black,
       inner sep=1pt,font=\scriptsize,align=center] {complete\\join} (-1.43,0.95);
\end{tikzpicture}
\caption{A graph in $\mathcal W_{n,s}$, where $h+x=n-s$.
Solid lines represent complete joins between consecutive parts, and the dashed arrow indicates the join of $K_{s-3}$ with all five parts.}
\label{fig1}
\end{figure}

When the set of values of $\mathcal N_H(G)$ over all $n$-vertex $F$-saturated graphs $G$ has at least two elements, we denote its second smallest element by $\operatorname{sat}_2(n,H,F)$.
For $r=2$, the set of possible edge counts is known; see Barefoot et al.~\cite{BCFFH95}, Amin, Faudree and Gould~\cite{AFG12}, and Amin et al.~\cite{AFGS13}.
For $r\ge3$, a candidate for the second value comes from the classification of $K_s$-saturated graphs of minimum degree $s-1$ by Kritschgau et al.~\cite{KMTT20}.
For nonnegative integers $a_1,\ldots,a_5$, the \emph{blow-up} $C_5[a_1,a_2,a_3,a_4,a_5]$ is obtained
by replacing the $i$th vertex of a $5$-cycle, in cyclic order, with an independent set $A_i$ of size $a_i$.
Two vertices in different sets are adjacent precisely when their corresponding vertices on the cycle are consecutive.
For $n\ge s+2$, let $\mathcal W_{n,s}$ be the family of all graphs isomorphic to
$K_{s-3}\vee C_5[h,1,x,1,1]$, where $h$ and $x$ are positive integers with $h+x=n-s$ (see Figure~\ref{fig1} for an illustration).

\vspace{15pt}
\vspace{10pt}

Kritschgau et al.~\cite{KMTT20} observed that the member with $x=1$ minimizes the number of $r$-cliques
among $n$-vertex $K_s$-saturated graphs of minimum degree $s-1$.
In answer to Problem~\ref{prob1.2}, we show that for all sufficiently large $n$,
the graphs attaining the second smallest value are precisely the members of $\mathcal W_{n,s}$. Put
\begin{align}
 g_{r,s}(n)=f_{r,s}(n)+(n-s-1)\binom{s-3}{r-2}. \label{eqn2}
\end{align}

\begin{theo}\label{theo1.3}
Let $s>r\ge3$ be fixed. For all sufficiently large $n$, every $n$-vertex $K_s$-saturated graph $G$ not isomorphic to $J_{n,s}$ satisfies
\begin{align}
 \mathcal N_{K_r}(G)\ge g_{r,s}(n). \label{eqn3}
\end{align}
Equality holds if and only if $G\in\mathcal W_{n,s}$. In particular, $\operatorname{sat}_2(n,K_r,K_s)=g_{r,s}(n)$.
\end{theo}

Chakraborti and Loh~\cite{CL20} observed that Theorem~\ref{theo1.1} fails for $c_{r,s}=\binom{s-3}{r-2}$.
By~\eqref{eqn2} and Theorem~\ref{theo1.3}, the difference between the two smallest values, divided by $n$, tends to this constant from below.
Hence every smaller positive constant is admissible, and $\binom{s-3}{r-2}$ is the supremum of the admissible constants.

For example, consider the number of triangles in an $n$-vertex $K_4$-saturated graph.
As Timmons et al.~\cite{TCCD20} observed, the classification in~\cite{KMTT20} implies that for $n\ge6$ and minimum degree $3$,
the minimum is $2n-7$, attained precisely by the members of $\mathcal W_{n,4}$.
For minimum degree $4$, they proved that the minimum is $2n-4$ for $n\ge15$.
Theorem~\ref{theo1.3} shows that for all sufficiently large $n$, the second smallest number of triangles is $2n-7$ without any restriction on the minimum degree.

Our second problem concerns the asymptotic behavior of $\operatorname{sat}(n,K_r,F)$ for a fixed forbidden graph $F$.
For $s>r\ge3$, Theorem~\ref{theo1.1} and~\eqref{eqn1} give
\begin{align}
 \lim_{n\to\infty}\frac{\operatorname{sat}(n,K_r,K_s)}{n}=\binom{s-2}{r-1}.\notag
\end{align}
For $r=2$, K\'aszonyi and Tuza~\cite{KT86} proved that $\operatorname{sat}(n,F)=O(n)$ for every fixed graph $F$ with at least one edge.
Tuza~\cite{Tu86} proposed the following conjecture.

\begin{conj}\label{conj1.4}
Let $F$ be a graph with at least one edge. Then $\operatorname{sat}(n,F)/n$ converges as $n\to\infty$.
\end{conj}

A result of Truszczy\'nski and Tuza~\cite{TT91}, with a corrected proof by Calbet and Freschi~\cite{CF26},
implies convergence whenever $\liminf_{n\to\infty}\operatorname{sat}(n,F)/n<1$.

More generally, Kritschgau et al.~\cite{KMTT20} proved that $\operatorname{sat}(n,K_r,F)=O(n)$ for every fixed $r\ge2$ and every fixed graph $F$ with at least one edge.
It is natural to ask whether the ratio to $n$ must converge.
Let $\mathcal F$ be a family of graphs, each having at least one edge. A graph is \emph{$\mathcal F$-saturated} if it contains no copy of any member of $\mathcal F$
but adding any missing edge creates a copy of some member of $\mathcal F$.
We write $\operatorname{sat}(n,K_r,\mathcal F)$ for the minimum number of $r$-cliques in such a graph of order $n$.
Pikhurko~\cite{Pi04} gave a family of four graphs for which $\operatorname{sat}(n,K_2,\mathcal F)/n$ does not converge.
For each $r\ge2$, Chakraborti and Loh~\cite{CL20} constructed infinitely many families of three graphs for which
$\operatorname{sat}(n,K_r,\mathcal F)/n$ does not converge. They asked the following question for a single forbidden graph.

\begin{prob}\label{prob1.5}
For a fixed integer $r\ge2$, does the limit $\lim_{n\to\infty}\operatorname{sat}(n,K_r,F)/n$ exist for every graph $F$ with at least one edge?
\end{prob}

For $r=2$, Problem~\ref{prob1.5} reduces to Conjecture~\ref{conj1.4}.
Very recently, Lu, Pan and Zhang~\cite{LPZ26} disproved Tuza's conjecture by constructing a graph of order $111$ that remains connected after the deletion of any two vertices.
Inspired by their construction, we give a negative answer to Problem~\ref{prob1.5} for every $r\ge3$.

\begin{theo}\label{theo1.6}
There is a graph $H$ of order $147$ such that for all integers $r\ge3$ and $L\ge1200(r-2)$,
the graph $F=K_L\vee H$ satisfies
\begin{align}
 \lim_{m\to\infty}\frac{\operatorname{sat}(P+qm,K_r,F)}{P+qm}
 =\frac{\binom{P+q}{r}-\binom{P}{r}}{q}
 <\liminf_{\substack{n\to\infty\\ n\not\equiv P\;(\mathrm{mod}\,q)}}
       \frac{\operatorname{sat}(n,K_r,F)}{n},\notag
\end{align}
where $P=L+14$ and $q=37$. In particular, $\operatorname{sat}(n,K_r,F)/n$ does not converge.
\end{theo}

For any integer $r_0\ge3$, taking $L=1200(r_0-2)$ in Theorem~\ref{theo1.6} gives a single graph
of order $1200(r_0-2)+147$ that works simultaneously for all $3\le r\le r_0$.
No fixed graph $F$ can work for arbitrarily large $r$, since every $K_r$ with $r\ge |V(F)|$ contains a copy of $F$.
The graph $H$ itself gives a counterexample for $r=2$, although it is larger than the graph of Lu, Pan and Zhang~\cite{LPZ26}.
We do not claim that our counterexamples have minimum order.
For $r\ge3$, the same construction with $L=75(r-2)$ gives a counterexample of order $75r-3$.
This requires the sunflower lemma of Erd\H{o}s and Rado~\cite{ER60} and a refinement of the counting argument in Lemma~\ref{lem7.3}.
We present only the shorter proof for $L\ge1200(r-2)$.

We now turn to cycles. Kritschgau et al.~\cite{KMTT20} (see also Currie et al.~\cite{CFFS21}) posed the following two problems.

\begin{prob}\label{prob1.7}
Determine if $\operatorname{sat}(n,K_3,C_4)>0$ for infinitely many $n$.
\end{prob}

\begin{prob}\label{prob1.8}
Determine if $\operatorname{sat}(n,C_4,C_6)>0$ for infinitely many $n$.
\end{prob}

Since $\operatorname{sat}(n,H,F)=0$ if and only if there is an $H$-free $F$-saturated graph of order $n$,
to answer either problem in the negative it suffices to construct such a graph for every sufficiently large $n$.

Problem~\ref{prob1.7} concerns the case $k=4$ of a more general question about triangle-free $C_k$-saturated graphs. Kritschgau et al.~\cite{KMTT20} proved that $\operatorname{sat}(n,K_3,C_k)=0$ for $k\ge5$ and $n\ge2k+2$.
For $k=4$, they obtained the bound $\operatorname{sat}(n,K_3,C_4)\le\lfloor(n-1)/2\rfloor$ and found triangle-free $C_4$-saturated graphs of orders $5$, $10$ and $50$ (the $5$-cycle, the Petersen graph and the Hoffman--Singleton graph), as well as examples for $8\le n\le24$ and $n=32$.
Some of these examples came from graphs of girth at least five studied by Miller and Codish~\cite{MC17}.
Chodok, Songsuwan and Kaemawichanurat~\cite{CSK26} found intervals of attainable edge counts near the minimum for $C_4$-saturated graphs without the triangle-free condition.
Nagy~\cite{Na26} constructed dense graphs of girth at least five for every sufficiently large order, but adding isolated vertices to attain a prescribed order prevents $C_4$-saturation.

Kritschgau et al.~\cite{KMTT20} also proved that $\operatorname{sat}(n,C_4,C_k)=0$ for $k\in\{7,8,9,10\}$ and $n\ge111$.
For $k=6$, the case of Problem~\ref{prob1.8}, they found $C_4$-free $C_6$-saturated graphs of orders $14$, $15$, $18$, $20$, $22$, $26$ and $28$, the last being the Coxeter graph.
They also proved that $\operatorname{sat}(10j+1,C_4,C_6)\le2j$ for every integer $j\ge1$.
Lan et al.~\cite{LSWZ25} studied the ordinary saturation number $\operatorname{sat}(n,C_6)$, which counts edges rather than four-cycles.
Liu, Wang and Gong~\cite{LWG26} minimized the number of edges in graphs containing none of $C_4,C_5,C_6$ in which adding any missing edge creates at least one of these cycles.

Timmons~\cite{Ti19} proved that $\operatorname{sat}(n,C_\ell,C_{2k})=0$ for odd $\ell\ge5$, $2k\ge\ell+5$ and $n\ge2k\ell$.
This result does not cover either of the two pairs of cycles above.

Our last two theorems give negative answers to Problems~\ref{prob1.7} and~\ref{prob1.8}, respectively.

\begin{theo}\label{theo1.9}
For every sufficiently large $n$, there is an $n$-vertex triangle-free $C_4$-saturated graph. Thus $\operatorname{sat}(n,K_3,C_4)=0$ for all sufficiently large $n$.
\end{theo}

\begin{theo}\label{theo1.10}
For every sufficiently large $n$, there is an $n$-vertex $C_4$-free $C_6$-saturated graph. Thus $\operatorname{sat}(n,C_4,C_6)=0$ for all sufficiently large $n$.
\end{theo}

To prove Theorem~\ref{theo1.3}, we first study the $(s-2)$-cliques in a vertex neighborhood.
Using the set-pairs inequality of Bollob\'as~\cite{Bo65}, we find a set $L$ of $n-o(n)$ vertices
such that all but $o(n)$ vertices $v$ of $L$ lie in two distinct $(s-1)$-cliques meeting $L$ only at $v$.
We count $r$-cliques through these vertices and use the neighborhood structure to characterize equality.

For Theorem~\ref{theo1.6}, we join a fixed clique to disjoint copies of $K_{37}$.
A weighted count of $r$-cliques shows that every sequence of $F$-saturated graphs with
$|V(G)|\to\infty$ and $\mathcal N_{K_r}(G)/|V(G)|$ tending to the limit along $n\equiv P\pmod{37}$ in Theorem~\ref{theo1.6} eventually consists of graphs of this form.
This explains the congruence condition on the order.

To prove Theorems~\ref{theo1.9} and~\ref{theo1.10}, we use polarity graphs from finite geometry, following Parsons~\cite{Pa76} for the projective plane and Lazebnik, Ustimenko and Woldar~\cite{LUW99} for the generalized quadrangle.
For each pair of nonadjacent vertices, we find many paths of length three or five sharing only their endpoints.
We then choose an induced subgraph of the required order in which each remaining nonadjacent pair retains such a path.

The remainder of the paper is organized as follows.
In Section~2, we give a lemma for retaining paths of a prescribed length in an induced subgraph of a given order.
In Sections~3 and~4, we count the cliques in the extremal graphs and analyze the cliques in vertex neighborhoods.
In Section~5, we bound the number of exceptional vertices, and in Section~6, we use this bound to prove Theorem~\ref{theo1.3}.
In Section~7, we construct the counterexamples and prove Theorem~\ref{theo1.6}.
Finally, in Sections~8 and~9, we prove Theorems~\ref{theo1.9} and~\ref{theo1.10}, respectively.

\section{Preliminaries}

In this section, we fix some notation and prove a lemma used in the proofs of
Theorems~\ref{theo1.9} and~\ref{theo1.10}. The lemma allows us to
prescribe the order of a saturated graph while retaining the forbidden-subgraph
conditions of the original construction.

We write $e(G)=|E(G)|$. For $S\subseteq V(G)$, the induced subgraph $G[S]$ has vertex set $S$ and all edges of $G$ with both ends in $S$.
We say that $v$ \emph{misses} a vertex $u\ne v$ if $uv$ is a nonedge.
A vertex outside $S$ is \emph{complete to} $S$ if it is adjacent to every vertex of $S$.
We say that two disjoint sets are complete to each other if they form a complete join.
We write $G-S=G[V(G)\setminus S]$ and abbreviate $\mathcal N_{K_r}(G)$ to $\mathcal N_r(G)$.

A path has distinct vertices, its length is its number of edges, and its internal vertices are those other than its two ends.
Paths with the same ends are \emph{internally disjoint} if they have no internal vertex in common.
The distance between two vertices is the length of a shortest path joining them, or $\infty$ if no such path exists.
A component is a maximal connected subgraph, and a forest is a graph with no cycles.
A graph property is \emph{hereditary} if it is preserved under taking induced subgraphs.

A $C_k$-free graph is $C_k$-saturated if and only if every two nonadjacent
vertices are joined by a path of length $k-1$: adding the missing edge closes
such a path into a $k$-cycle, and deleting the new edge from any such cycle
recovers the path.

\begin{lem}\label{lem2.1}
Fix $k\ge3$. Let $(H_j)_{j\ge1}$ be a sequence of $C_k$-free graphs
of strictly increasing orders $n_j$. Let $m_j>0$ be real numbers and suppose that, for all sufficiently large $j$, every
pair of nonadjacent vertices of $H_j$ is joined by at least $m_j$
internally disjoint paths of length $k-1$. If, for some $0<\eta<1$,
\begin{align}
 n_{j-1}/n_j\ge\eta\quad\text{for all sufficiently large }j,
 \qquad m_j/\log n_j\longrightarrow\infty, \notag
\end{align}
then for every sufficiently large $n$, some $H_j$ has an induced
$C_k$-saturated subgraph of order $n$. This subgraph retains every
hereditary property common to the graphs $H_j$.
\end{lem}

\pf Let $j$ be the least index such that $n_j\ge n$ and put $N=n_j$.
Since $j\to\infty$ as $n\to\infty$, for all sufficiently large $n$ we have
$\eta N\le n_{j-1}<n\le N$.

We seek a set of at most $n$ vertices containing the internal vertices of a path of length $k-1$ for every nonedge of $H_j$.
Include each vertex independently in a random set $R$ with probability $p=\eta/2$.
Writing $\Pr$ and $\mathbb E$ for probability and expectation, we have $\mathbb E|R|=\sum_{v\in V(H_j)}\Pr(v\in R)=pN$ by linearity. Markov's inequality gives
\begin{align}
 \Pr(|R|>n)\le\Pr(|R|\ge n)\le\frac{\mathbb E|R|}{n}
 =\frac{\eta N}{2n}<\frac12. \notag
\end{align}

For each nonedge $uv$ of $H_j$, fix $\lceil m_j\rceil$ internally disjoint
paths of length $k-1$ from $u$ to $v$. Let $A_{uv}$ be the event that none of these paths
has all its internal vertices in $R$. For each path these $k-2$ vertices all belong to $R$ with probability $p^{k-2}$.
For fixed $u,v$, these events are independent because the sets of internal vertices are disjoint.
We impose no condition on the two ends.
As $p^{k-2}$ is a positive constant and $m_j/\log N\to\infty$, we have
$p^{k-2}m_j\ge3\log N$ for all sufficiently large $n$. Using $1-x\le e^{-x}$, we obtain
\begin{align}
 \Pr(A_{uv})=(1-p^{k-2})^{\lceil m_j\rceil}
 \le e^{-p^{k-2}m_j}\le N^{-3}. \notag
\end{align}
Summing over the at most $\binom{N}{2}$ nonedges of $H_j$, the union bound gives
\begin{align}
 \Pr\left(\{|R|>n\}\cup\bigcup_{uv}A_{uv}\right)
 \le \Pr(|R|>n)+\sum_{uv}\Pr(A_{uv})
 <\frac12+\binom{N}{2}N^{-3}<1. \notag
\end{align}
No independence between different nonedges is needed.
Thus there is a set $R$ of size at most $n$ such that every pair of nonadjacent
vertices of $H_j$ is joined by a path of length $k-1$ with all internal vertices in $R$.

Since $|R|\le n\le N$, we may add any $n-|R|$ vertices of $V(H_j)\setminus R$
to $R$ to obtain a set $S$ of size $n$. Every nonedge $uv$ of $H_j[S]$ is also
a nonedge of $H_j$. Even if one or both of $u$ and $v$ were added in this last step,
the corresponding path lies in $H_j[S]$, since its internal vertices lie in $R\subseteq S$.
Thus adding $uv$ creates a $C_k$. As $H_j[S]$ is an induced subgraph of $H_j$,
it is $C_k$-free and inherits every hereditary property common to the graphs $H_j$.
Hence $H_j[S]$ is the required $C_k$-saturated graph. \qed

\section{The five-cycle construction and an edge partition}

In this section, we count the $r$-cliques in a family of $K_s$-saturated graphs described by
Kritschgau et al.~\cite{KMTT20}. We then record an edge partition used to prove the matching lower bound.

Throughout Sections~3--6, fix integers $s>r\ge3$ and put
\begin{align}
 t=s-2,\qquad k=r-1,\qquad a=\binom{t}{k},\qquad b=\binom{t-1}{k-1}.\notag
\end{align}
For a graph $G$ and $v\in V(G)$, let $q_r(v)$ denote the number of $r$-cliques of $G$ containing $v$.
For $L\subseteq V(G)$, define
\begin{align}
 \mathcal T(v)&=\{S\subseteq N_G(v): |S|=t,\ G[S]\cong K_t\}, &
 \mathcal T_L(v)&=\{S\in\mathcal T(v): S\cap L=\emptyset\}.\notag
\end{align}
Thus $\mathcal T(v)$ consists of the $(s-1)$-cliques through $v$ with $v$ deleted.
If $uv$ is a nonedge of a $K_s$-saturated graph, the other $s-2$ vertices of a new $K_s$ in $G+uv$ form a $t$-clique in $N_G(u)\cap N_G(v)$.

For integers $h\ge1$ and $x,y\ge0$, set $n=s-1+h+x+y$ and $B=C_5[h,1,x,y,1]$.
For $x\ge1$ and $y=1$, the graph $K_{s-3}\vee B$ is the one shown in Figure~\ref{fig1}.
The graph $B$ is triangle-free, even if a part is empty. It has $h+x+y+2$ vertices
and $2h+x+y+xy$ edges. An $r$-clique of $K_{s-3}\vee B$ meets $B$ in at most two vertices;
if there are two, they form an edge of $B$. Hence
\begin{align}
 \mathcal N_r(K_{s-3}\vee B)
 &=\binom{s-3}{r}+|V(B)|\binom{s-3}{r-1}+e(B)b \notag\\*
 &=g_{r,s}(n)+b(x-1)(y-1).\label{eqn4}
\end{align}
For the second equality, compare $B$ with the star $K_{1,n-s+2}$ in
$J_{n,s}=K_{s-3}\vee K_{1,n-s+2}$. The orders agree, so only the edge term changes;
using~\eqref{eqn2} gives $b(e(B)-(n-s+2)-(n-s-1))=b(x-1)(y-1)$.

\begin{prop}\label{prop3.1}
Let $h,x,y\ge1$ and put $n=s-1+h+x+y$.  Then
$K_{s-3}\vee C_5[h,1,x,y,1]$ is $K_s$-saturated. It has exactly $g_{r,s}(n)$ copies
of $K_r$ if and only if $x=1$ or $y=1$.
\end{prop}

\pf Every nonedge of the join has both ends in the blow-up.
If they lie in the same part, any vertex in either neighboring part is a common neighbor.
Otherwise their parts are at distance two on the $5$-cycle, and any vertex in the intervening part is a common neighbor.
Thus adding the nonedge creates a triangle in the blow-up, which extends to a $K_s$ with the $s-3$ vertices of the clique.
The join itself is $K_s$-free since the blow-up is triangle-free.
The second assertion follows from~\eqref{eqn4} since $b>0$. \qed

\bigskip

Following Chakraborti and Loh~\cite{CL20}, for a graph $G$ let $E_1$ consist of the edges of $G$ that lie in
an $r$-clique, put $E_2=E(G)\setminus E_1$, and write $G_i=(V(G),E_i)$ for $i=1,2$.
We record three consequences of this partition.

\begin{lem}\label{lem3.2}
Let $G$ be $K_s$-saturated. Then
\begin{itemize}
\item [$($i$)$] $G_2$ is $K_r$-free, and $e(G_1)\le\binom{r}{2}\mathcal N_r(G)$;
\item [$($ii$)$] every edge of an $(s-1)$-clique lies in $E_1$;
\item [$($iii$)$] for each nonedge $uv$, the graph $G_1[N_{G_1}(u)\cap N_{G_1}(v)]$ contains a $K_t$.
\end{itemize}
\end{lem}

\pf Part (i) follows from the definition of $E_1$ by counting the edges in the $r$-cliques
with multiplicity, and (ii) follows from $r\le s-1$.
For (iii), let $S$ consist of the other $s-2$ vertices of a new $K_s$ in $G+uv$.
Both $S\cup\{u\}$ and $S\cup\{v\}$ are $(s-1)$-cliques in $G$, so (ii) gives the assertion. \qed

\section{Cliques in vertex neighborhoods}

In this section, we show that if $n\ge2s-2$ and an $n$-vertex graph $G\not\cong J_{n,s}$ is $K_s$-saturated and has at most $g_{r,s}(n)$ copies of $K_r$,
then either $G\in\mathcal W_{n,s}$ or every vertex in an $(s-1)$-clique belongs to more than $a+b$ copies of $K_r$.

\begin{lem}\label{lem4.1}\textup{(Kritschgau et al.~\cite{KMTT20})}
If $G$ is an $n$-vertex $K_s$-saturated graph with $n\ge 2s-2$ and $|\mathcal T(v)|=1$ for some $v\in V(G)$, then $G\cong J_{n,s}$.
\end{lem}

Indeed, Kritschgau et al.~\cite{KMTT20} showed that no such $v$ exists when $\delta(G)\ge s-1$ and that $G\cong J_{n,s}$ when $\delta(G)\le s-2$.

We next give a partition used in the proofs of the following two lemmas.
Suppose that $\mathcal T(v)$ consists of exactly two sets $A,B$ in a $K_s$-saturated graph $G$.
Every vertex of $R=V(G)\setminus N_G(v)$ is complete to $A$ or to $B$:
this is clear for $v$, and follows by saturation for each nonneighbor of $v$.
Partition $R$ into $T,X,Y$ according as a vertex is complete to both sets, only to $A$, or only to $B$.
In particular, $v\in T$.

Both $T\cup X$ and $T\cup Y$ are independent, since an edge in either set extends to a $K_s$ with $A$ or $B$.
Moreover, $X$ is complete to $Y$. Otherwise take a nonedge $uu'$ with $u\in X$ and $u'\in Y$.
Their neighbors in $R$ lie in $Y$ and $X$, respectively. Thus a $t$-clique in their common neighborhood must lie in $N_G(v)$.
It is therefore $A$ or $B$, neither of which is complete to both $u$ and $u'$.

Each $u\in X$ misses exactly one vertex of $B$.
Indeed, choose $b_0\in B\setminus A$ nonadjacent to $u$, and let $F$ be a $t$-clique in $N_G(u)\cap N_G(b_0)$.
If $F\subseteq N_G(v)$, then $F\cup\{v,b_0\}$ is a $K_s$, a contradiction.
Thus $F$ meets $R$, and it does so in just one vertex $u'$ since $F\cap R\subseteq Y$ and $Y$ is independent.
Now $(F\setminus\{u'\})\cup\{b_0\}$ is a $t$-clique in $N_G(v)$ containing $b_0\notin A$.
It must be $B$, so $u$ is complete to $B\setminus\{b_0\}$.
By symmetry, each $u'\in Y$ misses exactly one vertex of $A$.
In particular, the vertex $u'$ found above shows that $X\ne\emptyset$ implies $Y\ne\emptyset$, and the converse follows by symmetry.

\begin{lem}\label{lem4.2}
Let $G$ be an $n$-vertex $K_s$-saturated graph.
If $\mathcal T(v)=\{C\cup\{p\},C\cup\{q\}\}$ for some $v$, where $|C|=t-1$ and $p\ne q$, then
\begin{align}
 G&\cong K_{s-3}\vee C_5[h,1,x,y,1],\label{eqn5}\\
 \mathcal N_r(G)-g_{r,s}(n)&=b(x-1)(y-1)\ge0,\label{eqn6}
\end{align}
where $h\ge1$ and either $x,y\ge1$ or $x=y=0$.
\end{lem}

\pf Use the partition above with $A=C\cup\{p\}$ and $B=C\cup\{q\}$.
The edge $pq$ is absent since $C\cup\{v,p,q\}$ cannot be a clique.
Since every vertex of $R$ is complete to $C$, each vertex of $X$ misses $q$ and each vertex of $Y$ misses $p$.
We claim that $W=N_G(v)\setminus(C\cup\{p,q\})$ is empty.

For $w\in W$ and any nonedge $wz$, let $F$ be a $t$-clique in $N_G(w)\cap N_G(z)$.
We have $|F\cap R|\ge2$.
Otherwise $w$ together with $t-1$ vertices of $F\cap N_G(v)$ would give a third member of $\mathcal T(v)$.
The only edges of $G[R]$ are those between $X$ and $Y$, so $F\cap R$ consists of one vertex of each set.
This rules out $z=p$, since $F\subseteq N_G(z)$ but $p$ has no neighbor in $Y$.
Consequently $p$ is complete to $W$.

Suppose now that $w\in W$. It must miss some vertex of $C$, for otherwise $C\cup\{w\}$ is a third member of $\mathcal T(v)$.
Take $F$ as above for this nonedge.
Neither $p$ nor $q$ is adjacent to both ends of the edge in $F\cap R$,
so $F\setminus R$ consists of $t-2$ pairwise adjacent vertices in $C\cup W$ (possibly none).
Now $w$ is complete to $F$ and $p$ is complete to $C\cup W$.
Thus $(F\setminus R)\cup\{w,p\}$ is a $t$-clique in $N_G(v)$ containing $w$, again a contradiction.
Hence $W=\emptyset$.

Now $C$ is complete to the rest of $G$, and the five independent sets
$T,\{p\},X,Y,\{q\}$ have all edges between consecutive sets in this cyclic order and no others.
This gives~\eqref{eqn5} with $h=|T|$, $x=|X|$ and $y=|Y|$.
Since $X$ is empty exactly when $Y$ is empty,~\eqref{eqn4} gives~\eqref{eqn6}. \qed

\bigskip

When $s=r+1$, two $(r-1)$-cliques in $N_G(v)$ need not have a common $(r-2)$-clique.
We handle this case by forming a forest on the $r$-cliques of $G$. Each edge exchanges
two nonadjacent vertices. We distinguish the components by the possible bijections from a clique to a fixed clique.

\begin{lem}\label{lem4.3}
Let $r\ge3$, and let $G$ be a $K_{r+1}$-saturated graph. Suppose that a vertex
$v$ belongs to exactly two copies $\{v\}\cup A$ and $\{v\}\cup B$ of $K_r$,
where $A,B\subseteq N_G(v)$ and $|A\cap B|\le r-3$. Then
\begin{align}\label{eqn7}
 \mathcal N_r(G)\ge 2|V(G)|-2r+1.
\end{align}
\end{lem}

\pf Apply the partition $T,X,Y$ preceding Lemma~\ref{lem4.2} with $s=r+1$.
Indeed, $t=r-1$ and $\mathcal T(v)=\{A,B\}$ by hypothesis. Put
\begin{align}
 S=A\cup\{v\},\qquad U=X\cup(T\setminus\{v\}),\qquad Z=V(G)\setminus(S\cup U).\notag
\end{align}
For $w\in V(G)$ let $D(w)=S\setminus N_G(w)$.
Thus $D(p)=\{p\}$ for $p\in S$, and $D(w)=\{v\}$ for $w\in U$.
We claim that $|D(w)|\ge2$ for $w\in Z$.
Indeed, $D(w)$ cannot be empty since $G$ is $K_{r+1}$-free.
If $D(w)=\{v\}$, then $w$ lies in $R\setminus\{v\}$ and is complete to $A$, so $w\in U$.
If $D(w)=\{p\}$ with $p\in A$, then $(A\setminus\{p\})\cup\{w\}$ is an $(r-1)$-clique in $N_G(v)$
different from $A$ and meeting $A$ in $r-2$ vertices. It cannot be $B$, proving the claim.

For an $r$-clique $K$, call a bijection $\phi:K\to S$ \emph{compatible} if $\phi(w)\in D(w)$ for all $w\in K$.
We apply Hall's theorem~\cite{Ha35} to the sets $D(w)$, $w\in K$.
For $J\subseteq K$ put $I=\bigcup_{w\in J}D(w)$.
Every vertex of $S\setminus I$ is adjacent to every vertex of $J$, so these sets are disjoint and their union is a clique.
Since $G$ is $K_{r+1}$-free, $r-|I|+|J|\le r$, that is, $|I|\ge|J|$.
Thus we can choose distinct representatives $\phi(w)\in D(w)$, which give a bijection since $|K|=|S|$.

We construct a graph $H$ whose vertices are the $r$-cliques of $G$.
For $w\in Z$ and $p\in D(w)$, the pair $wp$ is a nonedge, so saturation gives an $(r-1)$-clique $F$ in $N_G(w)\cap N_G(p)$.
Each such $F$ gives a possible edge between $K=F\cup\{w\}$ and $K'=F\cup\{p\}$, called an \emph{exchange} with label $(w,p)$.
No vertex of $F$ can be assigned $p$, since all are adjacent to $p$.
Thus any compatible bijection $\phi$ on $K$ gives a compatible bijection $\phi'$ on $K'$ by the rule
\begin{align}
 \phi(w)=p,\qquad \phi'(p)=p,\qquad \phi'|_F=\phi|_F.\label{eqn8}
\end{align}
Conversely, any compatible bijection on $K'$ fixes $p$, since $D(p)=\{p\}$.
Replacing $p$ by $w$ and assigning $w$ to $p$ gives a compatible bijection on $K$, since $p\in D(w)$.
Thus an exchange preserves the number of compatible bijections.
It also preserves the intersection with $U$, since neither $w$ nor $p$ belongs to $U$.

Choose one exchange for every label $(w,p)$, with the following exception.
If $X\ne\emptyset$, fix $y_0\in Y$ and let $p_0$ be its unique nonneighbor in $A$.
For the label $(y_0,p_0)$ choose one exchange for each $u\in X$, using
$F=\{u\}\cup(A\setminus\{p_0\})$. Indeed, $y_0\in Z$ and $F$ is an $(r-1)$-clique in
$N_G(y_0)\cap N_G(p_0)$, since $u$ is complete to $A$ and $y_0$ is adjacent to $u$ and to every vertex of $A\setminus\{p_0\}$.
For each of these exchanges both cliques meet $U$ in precisely $\{u\}$.
Take just the chosen edges in $H$. Each edge determines its label by the two vertices exchanged,
one in $Z$ and one in $S$. Hence
\begin{align}
 e(H)=\sum_{w\in Z}|D(w)|+\max\{|X|-1,0\}\ge 2|Z|+|X|-1.\notag
\end{align}

We claim that $H$ is a forest. Suppose that $H$ contains a cycle.
All cliques on the cycle meet $U$ in the same set, whereas distinct exchanges with the same label have different intersections with $U$.
Thus all labels on the cycle are distinct.
Traverse the first edge, labelled $(w,p)$, from $K=F\cup\{w\}$ to $K'=F\cup\{p\}$.
Carry a compatible bijection on $K$ around the cycle by~\eqref{eqn8} and its inverse.
On returning to $K$, the resulting bijection must assign $w$ to $p$, since no vertex of $F$ can be assigned $p$.
Consider the last step at which $w$ reenters the clique. As $w\in Z$, this step replaces some $p'\in S$ by $w$ and assigns $w$ to $p'$.
All subsequent steps leave this assignment unchanged, so $p'=p$. This repeats the first label, a contradiction.

The $1+|U|$ cliques $S$ and $A\cup\{w\}$ for $w\in U$ have distinct intersections with $U$.
Each admits exactly one compatible bijection, since every vertex of $A$ must be fixed and the remaining vertex must be sent to $v$.
For $w\in T$, fix a compatible bijection $\phi$ on $B\cup\{w\}$.
It maps $w$ to $v$, fixes $A\cap B$ and maps $B\setminus A$ onto $A\setminus B$.
Each $z\in B\setminus A$ belongs to $Z$ and is adjacent to $v$ and every vertex of $A\cap B$.
Thus $D(z)\subseteq A\setminus B$ and $|D(z)|\ge2$.
For each such $z$, choose a successor $z'\ne z$ in $B\setminus A$ with $\phi(z')\in D(z)$.
Following successors until a vertex repeats gives a directed cycle of length at least two.
On this cycle replace the image of each vertex by the image of its successor.
This permutes the images on the cycle and leaves all other assignments unchanged, giving a second compatible bijection.

The $|T|$ cliques $B\cup\{w\}$ meet $U$ in $\emptyset$ for $w=v$ and in $\{w\}$ otherwise.
Thus distinct cliques within either list lie in different components of $H$ by their intersections with $U$.
No component meets both lists, since the number of compatible bijections is constant on a component.
Hence $H$ has at least $1+|U|+|T|$ components.
Since a forest has one more vertex than edge in each component,
\begin{align}
 \mathcal N_r(G)=|V(H)|\ge 2|Z|+|X|-1+1+|U|+|T|=2|Z|+2|U|+1=2|V(G)|-2r+1,\notag
\end{align}
where $|U|=|X|+|T|-1$. This proves~\eqref{eqn7}. \qed

\begin{lem}\label{lem4.4}
Let $s>r\ge3$ and $n\ge2s-2$. Let $G$ be an $n$-vertex $K_s$-saturated graph satisfying
\begin{align}\label{eqn9}
 G\not\cong J_{n,s}\qquad\text{and}\qquad \mathcal N_r(G)\le g_{r,s}(n).
\end{align}
Then either $G\in\mathcal W_{n,s}$ or every vertex $v$ with $\mathcal T(v)\ne\emptyset$ satisfies $q_r(v)\ge a+b+1$.
\end{lem}

\pf Suppose $G\notin\mathcal W_{n,s}$ and take $v$ with $\mathcal T(v)\ne\emptyset$.
By Lemma~\ref{lem4.1}, we may choose distinct $A,B\in\mathcal T(v)$.
Each member of $\binom{A}{k}\cup\binom{B}{k}$ extends with $v$ to an $r$-clique.
The common members of the two families are precisely the $k$-subsets of $A\cap B$, so
\begin{align}
 q_r(v)\ge 2\binom tk-\binom{|A\cap B|}{k}
 \ge 2\binom tk-\binom{t-1}{k}=a+b.\label{eqn10}
\end{align}
If there is a third member $C$ of $\mathcal T(v)$, choose a vertex in $C\setminus A$
and one in $C\setminus B$, possibly the same vertex.
Since $2\le k\le t$, some $k$-subset of $C$ contains both choices.
It lies in neither of the two families above and gives the required extra clique.

Thus we may assume $\mathcal T(v)=\{A,B\}$.
If $|A\cap B|=t-1$, Lemma~\ref{lem4.2} and~\eqref{eqn9} force equality in~\eqref{eqn6}.
Since $b>0$, we have $x=1$ or $y=1$, with all five parts in~\eqref{eqn5} nonempty.
Reversing the cyclic order if necessary, we may take $y=1$.
Then $h+x=n-s$, contrary to $G\notin\mathcal W_{n,s}$.

Hence $|A\cap B|\le t-2$. If $k<t$, the bound in~\eqref{eqn10} increases by at least
$\binom{t-1}{k}-\binom{t-2}{k}=\binom{t-2}{k-1}\ge1$.
If $k=t$, then $s=r+1$ and $v$ lies in exactly two $r$-cliques, with $|A\cap B|\le r-3$.
Here~\eqref{eqn1} and~\eqref{eqn2} give $g_{r,r+1}(n)=(n-r+1)+(n-r-2)=2n-2r-1$.
By Lemma~\ref{lem4.3}, $\mathcal N_r(G)\ge2n-2r+1=g_{r,r+1}(n)+2$, contrary to~\eqref{eqn9}. \qed

\section{A bounded exceptional set}

In this section, we bound the number of vertices $v$ in a set $L$ for which
$N_G(v)\setminus L$ contains at most one $t$-clique.
The bound depends on $r,s$ and the degrees in $G_1$ of the vertices of $L$, but not on $n$.

We use the following form of the set-pairs inequality of Bollob\'as~\cite{Bo65}.
Let $\alpha,\beta$ be nonnegative integers and $(A_i,B_i)$, $1\le i\le m$, pairs of finite sets
with $|A_i|\le\alpha$ and $|B_i|\le\beta$.
If $A_i\cap B_j=\emptyset$ holds precisely when $i=j$, then $m\le\binom{\alpha+\beta}{\alpha}$.

\begin{lem}\label{lem5.1}
Let $G\not\cong J_{n,s}$ be an $n$-vertex $K_s$-saturated graph with $n\ge2s-2$.
Let $D$ be a positive integer and $L\subseteq V(G)$ satisfy $d_{G_1}(v)\le D$ for every $v\in L$.
Then
\begin{align}
 \bigl|\{v\in L:|\mathcal T_L(v)|\le1\}\bigr|
 \le (1+D^2)(r-1)\binom{t+D^2}{t}.\label{eqn11}
\end{align}
\end{lem}

\pf Denote the set on the left of~\eqref{eqn11} by $U$.
Select vertices of $U$ one at a time. After selecting a vertex, discard it and all remaining candidates
reachable from it by one or two edges of $G_1[L]$.
As each step removes at most $1+D+D(D-1)=1+D^2$ candidates,
the set $I$ of selected vertices satisfies $|U|\le(1+D^2)|I|$.
In particular, no two vertices of $I$ are adjacent in $G_1$ or have a common $G_1$-neighbor in $L$.

Group the vertices $v\in I$ with $|\mathcal T_L(v)|=1$ according to their unique member of $\mathcal T_L(v)$.
Put each vertex with $\mathcal T_L(v)=\emptyset$ in a separate class.
If $v,w\in I$ are nonadjacent in $G$, Lemma~\ref{lem3.2}(iii) gives a $t$-clique in
$N_{G_1}(v)\cap N_{G_1}(w)$. This clique avoids $L$ by the choice of $I$,
so it is the unique member of both $\mathcal T_L(v)$ and $\mathcal T_L(w)$.
Thus vertices from different classes are adjacent in $G$, necessarily by edges of $E_2$.
Taking one vertex from each class gives a clique in $G_2$, so there are at most $r-1$ classes by Lemma~\ref{lem3.2}(i).

Consider a class $I'$ with at least two vertices, and write $\mathcal T_L(v)=\{Q\}$ for all $v\in I'$.
By Lemma~\ref{lem4.1}, for each $v\in I'$ we can choose a clique $F_v\in\mathcal T(v)$ different from $Q$.
In particular, $F_v\cap L\ne\emptyset$. Put
\begin{align}
 B_v=\left(\bigcup_{u\in N_{G_1}(v)\cap L}N_{G_1}(u)\right)\setminus N_G(v).\notag
\end{align}
There are at most $D$ choices for $u$, each with $d_{G_1}(u)\le D$ since $u\in L$.
Thus $|B_v|\le D^2$, while $F_v$ has size $t$ and is disjoint from $B_v$ since $F_v\subseteq N_G(v)$.

We claim that $B_v\cap F_w\ne\emptyset$ whenever $v,w$ are distinct vertices of $I'$.
Since $F_w\cup\{w\}$ is an $(s-1)$-clique, Lemma~\ref{lem3.2}(ii) and $vw\notin E_1$ give $v\notin F_w$.
If $v$ were complete to $F_w$, any $u\in F_w\cap L$ would be adjacent in $G_1$ to both $v$ and $w$,
by applying the same lemma to $F_w\cup\{v\}$ and $F_w\cup\{w\}$. This contradicts the choice of $I$.

Choose $z\in F_w$ nonadjacent to $v$. Since $v$ is complete to $Q$, we have $z\notin Q$.
Also $z$ is not complete to $Q$, for otherwise $Q\cup\{w,z\}$ would be a $K_s$.
By Lemma~\ref{lem3.2}(iii), there is a $t$-clique in $N_{G_1}(v)\cap N_{G_1}(z)$.
If this clique avoided $L$, it would belong to $\mathcal T_L(v)=\{Q\}$, forcing $z$ to be complete to $Q$.
Thus some vertex $u$ of the clique lies in $L$. Then $u\in N_{G_1}(v)\cap L$ and
$z\in N_{G_1}(u)\setminus N_G(v)$, so $z\in B_v\cap F_w$, as claimed.

The set-pairs inequality applied to $(F_v,B_v)$, $v\in I'$, gives $|I'|\le\binom{t+D^2}{t}$.
The same bound holds for a singleton class. Multiplying by the number of classes and using
$|U|\le(1+D^2)|I|$ proves~\eqref{eqn11}. \qed

\section{Proof of Theorem~\ref{theo1.3}}

In this section, we prove Theorem~\ref{theo1.3}.

\bigskip

\noindent\textbf{Proof of Theorem~\ref{theo1.3}.}
By~\eqref{eqn1} and~\eqref{eqn2}, $g_{r,s}(n)=(a+b)n+O(1)$.
Suppose that for arbitrarily large $n\ge2s-2$ there is a $K_s$-saturated graph $G$ satisfying~\eqref{eqn9} with $G\notin\mathcal W_{n,s}$.
Take $D=\lfloor\log n\rfloor$ and let
\begin{align}
 L=\{v:d_{G_1}(v)\le D\},\qquad L'=\{v\in L:|\mathcal T_L(v)|\ge2\}.\notag
\end{align}
By Lemma~\ref{lem3.2}(i),
\begin{align}
 D(n-|L|)\le2e(G_1)\le r(r-1)\mathcal N_r(G)=O(n).\label{eqn12}
\end{align}
Since $t$ is fixed, Lemma~\ref{lem5.1} gives
\begin{align}
 |L\setminus L'|\le(1+D^2)(r-1)\binom{t+D^2}{t}
 =O((\log n)^{2t+2})=o(n).\label{eqn13}
\end{align}
As $D\to\infty$,~\eqref{eqn12} and~\eqref{eqn13} imply $|L'|=n-o(n)$.

For each $v\in L'$, take distinct $A,B\in\mathcal T_L(v)$.
As in~\eqref{eqn10}, we may choose $a+b$ distinct members of $\binom{A}{k}\cup\binom{B}{k}$ and add $v$ to each.
These $r$-cliques meet $L$ only at $v$, so altogether we have chosen $(a+b)|L'|$ different $r$-cliques.

By Lemma~\ref{lem4.4}, $q_r(v)\ge a+b+1$ for every $v\in L'$.
Choose one further $r$-clique through each such $v$.
This clique cannot have been among the first $a+b$ chosen for a different vertex, since it contains $v$.
Each further clique can be chosen at most $r$ times, once for each of its vertices. Hence
\begin{align}
 \mathcal N_r(G)\ge\left(a+b+\frac1r\right)|L'|
 =\left(a+b+\frac1r\right)n-o(n)>g_{r,s}(n)\notag
\end{align}
for all sufficiently large $n$, contradicting~\eqref{eqn9}.

Thus for all sufficiently large $n$, every $G$ satisfying~\eqref{eqn9} belongs to $\mathcal W_{n,s}$.
Conversely, by Proposition~\ref{prop3.1}, every member of $\mathcal W_{n,s}$ is
$K_s$-saturated and has exactly $g_{r,s}(n)$ copies of $K_r$.
This proves~\eqref{eqn3} and characterizes equality.
The family is nonempty for $n\ge s+2$, since we may take $h=n-s-1$ and $x=1$.
As $J_{n,s}$ uniquely attains the minimum $f_{r,s}(n)<g_{r,s}(n)$ by
Theorem~\ref{theo1.1}, the second smallest value is $g_{r,s}(n)$. \qed

\section{Proof of Theorem~\ref{theo1.6}}

In this section, we construct the graph $H$ in Theorem~\ref{theo1.6} and determine the lower limit of $\operatorname{sat}(n,K_r,K_L\vee H)/n$.
We show that any sequence along which this lower limit is attained must eventually satisfy $n\equiv L+14\pmod{37}$.

\subsection{The construction and an upper bound}

Following Lu, Pan and Zhang~\cite{LPZ26}, we arrange four cliques around a central clique and add a single edge $ab$ between two of the outer cliques.
We change the sizes of the cliques and add $L$ universal vertices, that is, vertices adjacent to every other vertex.
These vertices will allow us to extend edges to $r$-cliques.

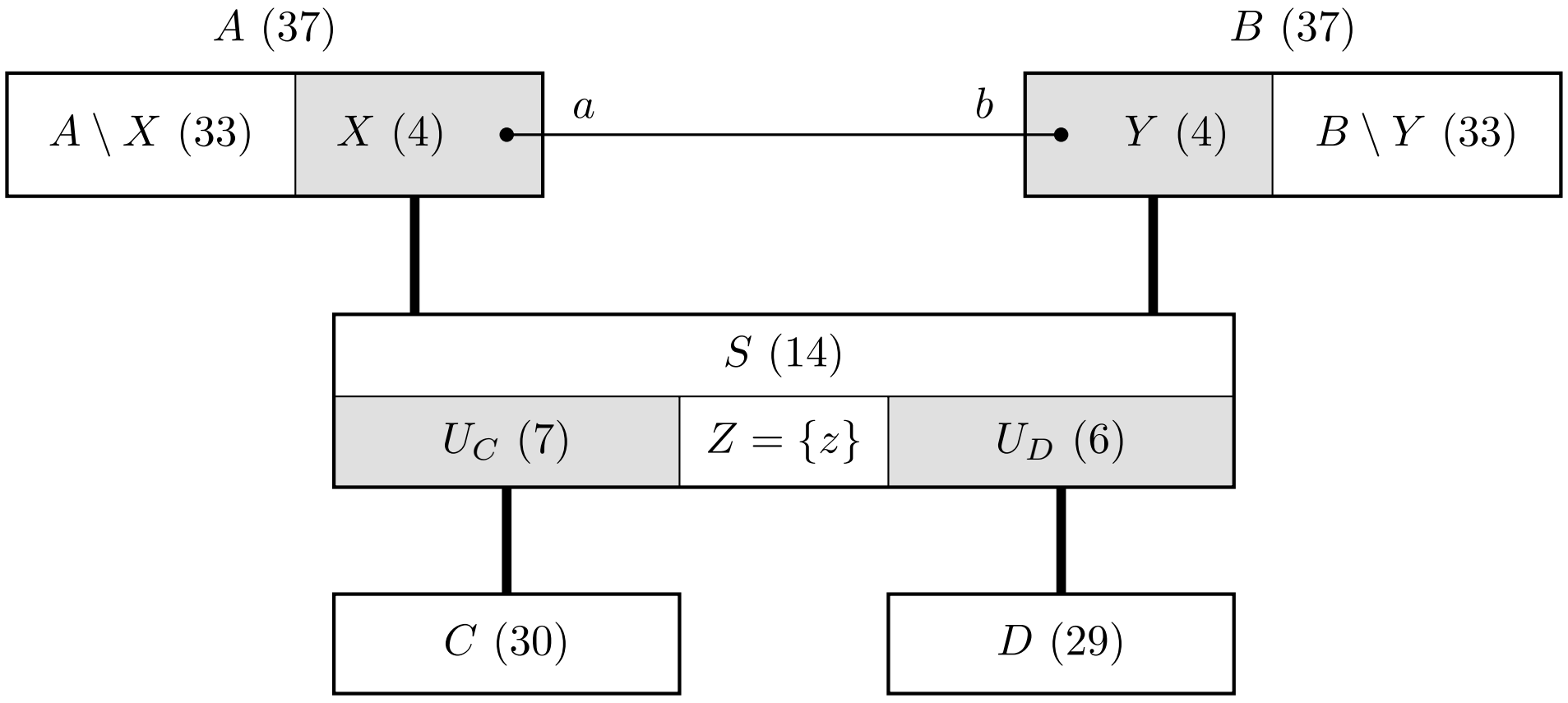
\begin{figure}[htb]
\centering
\begin{tikzpicture}[font=\small]
 \draw[line width=2.2pt] (-2.97,2.15)--(-2.97,1.20)
             ( 2.97,2.15)--( 2.97,1.20)
             (-2.23,-.19)--(-2.23,-1.05)
             ( 2.23,-.19)--( 2.23,-1.05);
 \fill[black!12] (-3.93,2.15) rectangle (-1.94,3.14);
 \fill[black!12] ( 3.93,2.15) rectangle ( 1.94,3.14);
 \draw[thick] (-6.25,2.15) rectangle (-1.94,3.14)
              ( 6.25,2.15) rectangle ( 1.94,3.14);
 \draw[thin] (-3.93,2.15)--(-3.93,3.14)
               ( 3.93,2.15)--( 3.93,3.14);
 \node at (-4.095,3.49) {$A\ (37)$};
 \node at ( 4.095,3.49) {$B\ (37)$};
 \node at (-5.09,2.645) {$A\setminus X\ (33)$};
 \node at ( 5.09,2.645) {$B\setminus Y\ (33)$};
 \node at (-3.16,2.645) {$X\ (4)$};
 \node at ( 3.16,2.645) {$Y\ (4)$};
 \draw[semithick] (-2.23,2.645)--(2.23,2.645);
 \fill (-2.23,2.645) circle (1.65pt) (2.23,2.645) circle (1.65pt);
 \node[above] at (-1.61,2.645) {$a$};
 \node[above] at ( 1.61,2.645) {$b$};
 \fill[black!12] (-3.62,-.19) rectangle (-.84,.54)
             ( 3.62,-.19) rectangle ( .84,.54);
 \draw[thick] (-3.62,-.19) rectangle (3.62,1.20);
 \draw[thin] (-3.62,.54)--(3.62,.54)
                (-.84,-.19)--(-.84,.54) (.84,-.19)--(.84,.54);
 \node at (0,.87) {$S\ (14)$};
 \node at (-2.23,.175) {$U_C\ (7)$};
 \node at (0,.175) {$Z=\{z\}$};
 \node at ( 2.23,.175) {$U_D\ (6)$};
 \draw[thick] (-3.62,-1.05) rectangle (-.84,-1.85)
              ( 3.62,-1.05) rectangle ( .84,-1.85);
 \node at (-2.23,-1.45) {$C\ (30)$};
 \node at ( 2.23,-1.45) {$D\ (29)$};
\end{tikzpicture}
\caption{The graph $H$. The five frames represent cliques, and numbers
in parentheses give set sizes. Thick lines indicate complete joins
between $X$ and $S$, $Y$ and $S$, $U_C$ and $C$, and $U_D$ and $D$.
The thin line represents the single edge $ab$.}
\label{fig2}
\end{figure}

Take disjoint cliques $A,B,C,D,S$ of orders
$37,37,30,29,14$, respectively. Choose $a\in X\subset A$ and
$b\in Y\subset B$ with $|X|=|Y|=4$. Partition $S$ into $U_C,U_D,Z$ with
$|U_C|=7$, $|U_D|=6$ and $Z=\{z\}$. Add the edge $ab$ and all edges
between $S$ and $X\cup Y$, between $U_C$ and $C$, and between $U_D$ and $D$.
There are no other edges. The resulting graph $H$, shown in Figure~\ref{fig2}, has order $147$.

\vspace{15pt}
\vspace{10pt}

Fix integers $r\ge3$ and $L\ge1200(r-2)$.
Let $F=K_L\vee H$, $P=L+14$ and $q=37$. Write $I$ for the vertex
set of $K_L$ and call its vertices \emph{apices}.
For a positive integer $m$, let $J_m=K_P\vee mK_q$, where $mK_q$ is the
disjoint union of $m$ copies of $K_q$. Call these copies the blocks
of $J_m$ and the $K_P$ its center. The graph $J_m$ has order $P+qm$.
Put
\begin{align}
 \sigma=\frac{\binom{P+q}{r}-\binom{P}{r}}{q}
       =\frac1q\sum_{i=0}^{q-1}\binom{P+i}{r-1}.
 \label{eqn14}
\end{align}

The second equality follows from Pascal's identity. The quantity
$q\sigma$ counts the $r$-cliques gained when we add a new block to
$J_m$ and join it to the center. For $m\ge4$, adding even one edge between two blocks creates a copy of $F$.

\begin{lem}\label{lem7.1}
For $m\ge4$, $J_m$ is $F$-saturated and
$\mathcal N_r(J_m)=\binom{P}{r}+qm\sigma$.
\end{lem}

\pf We first show that deleting any $P$ vertices from $F$ leaves a component of order greater
than $q$. If an apex remains, the remaining graph is connected and has order $|V(F)|-P=133$.
Otherwise all $L$ apices have been deleted, together with a set $T$ of $14$ vertices of $H$.
If $T=S$, the edge $ab$ joins the two intact $q$-cliques $A,B$.
Assume that some vertex of $S$ remains. If both $X$ and $Y$ retain a vertex, then
$(A\cup B\cup S)\setminus T$ induces a connected subgraph of order at least $2q$.
If only $X$ retains a vertex, then $Y\subseteq T$, the other case being symmetric.
At most $14-4=10$ vertices were deleted from $A\cup S$, so its remaining vertices form a connected subgraph of order at least $q+4$.
Finally, if $X\cup Y\subseteq T$, at most six vertices were deleted from $C\cup S$.
Some vertex of $U_C$ survives since $|U_C|=7$, so $(C\cup S)\setminus T$ induces a connected subgraph of order at least $30+14-6=q+1$.

If $J_m$ contained a copy of $F$, we could delete all vertices of $F$
mapped to the center and then enough further vertices to make $P$
deletions in total. Each remaining component would lie in a single
block, a contradiction.

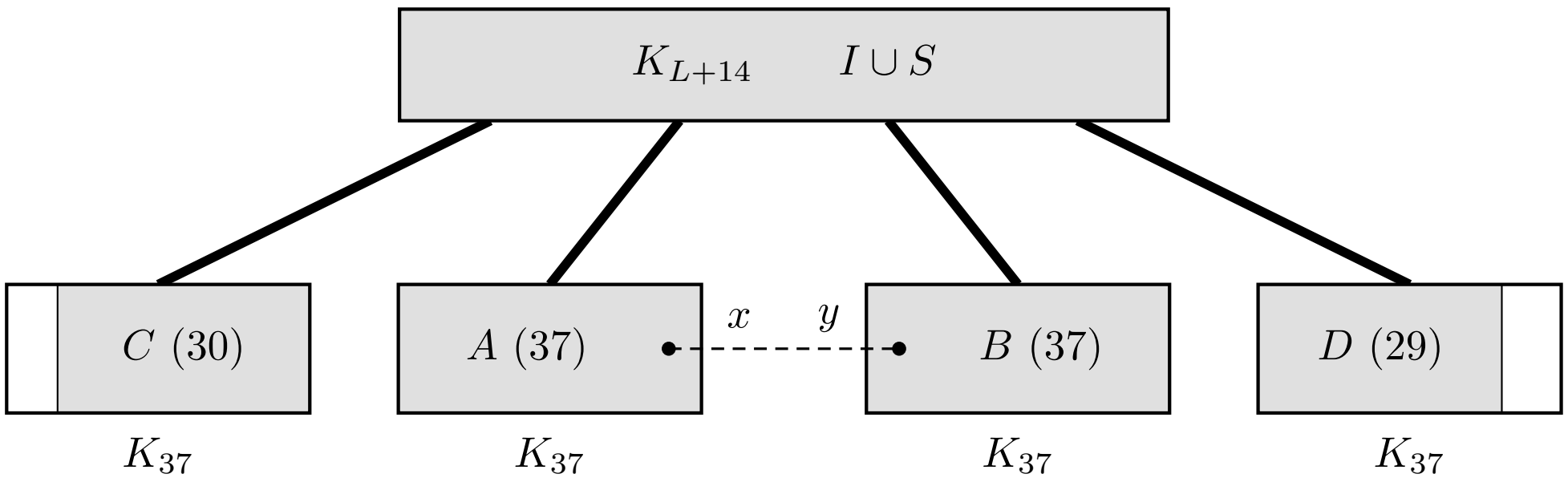
\begin{figure}[htb]
\centering
\begin{tikzpicture}[font=\small]
 \draw[line width=2.2pt] (-2.42,1.88)--(-5.16,.53)
             (-.86,1.88)--(-1.93,.53)
             (.86,1.88)--(1.93,.53)
             (2.42,1.88)--(5.16,.53);
 \draw[thick,fill=black!12] (-3.17,1.88) rectangle (3.17,2.80);
 \node at (0,2.34) {$K_{L+14}\qquad I\cup S$};
 \fill[black!12] (-5.99,-.53) rectangle (-3.91,.53)
             ( 5.92,-.53) rectangle ( 3.91,.53);
 \draw[thick] (-6.41,-.53) rectangle (-3.91,.53)
              ( 6.41,-.53) rectangle ( 3.91,.53);
 \draw[thin] (-5.99,-.53)--(-5.99,.53) (5.92,-.53)--(5.92,.53);
 \draw[thick,fill=black!12] (-3.18,-.53) rectangle (-.68,.53)
                        ( 3.18,-.53) rectangle ( .68,.53);
 \node at (-4.95,0) {$C\ (30)$};
 \node at ( 4.92,0) {$D\ (29)$};
 \node at (-2.12,0) {$A\ (37)$};
 \node at ( 2.12,0) {$B\ (37)$};
 \draw[semithick,densely dashed] (-.95,0)--(.95,0);
 \fill (-.95,0) circle (1.65pt) (.95,0) circle (1.65pt);
 \node at (-.37,.25) {$x$};
 \node at ( .37,.25) {$y$};
 \foreach \j in {-5.16,-1.93,1.93,5.16}
   \node at (\j,-.88) {$K_{37}$};
\end{tikzpicture}
\caption{A copy of $F$ in $J_m+xy$. Four blocks are shown. Each is
complete to the center. The dashed edge $xy$ plays the role
of $ab$. The shaded regions are used by the copy, leaving seven and
eight vertices unused in the blocks containing $C$ and $D$, respectively.}
\label{fig3}
\end{figure}

Conversely, each missing edge $xy$ of $J_m$ joins two distinct blocks.
In $J_m+xy$ map $a,b$ to $x,y$ and map $A,B$ onto the corresponding
blocks. Map $C,D$ into two other blocks and $I\cup S$ onto the
center, as shown in Figure~\ref{fig3}. The only edge of $F$ required between
different blocks is $ab$, and the center supplies every edge incident with $I\cup S$.
Thus $J_m$ is $F$-saturated.
Each block meets exactly $\binom{P+q}{r}-\binom{P}{r}=q\sigma$ copies of
$K_r$. No clique meets two blocks, and every remaining copy lies
in the center. This proves the formula for $\mathcal N_r(J_m)$. \qed

\vspace{15pt}

\subsection{A lower bound on the number of cliques}

For the rest of this section put $h=r-2$. As in Section~3, let $G_1$ be the spanning subgraph of $G$ formed by all edges that lie in $r$-cliques of $G$.
We call these edges \emph{active} and all other edges of $G$ \emph{inactive}.
The \emph{active neighbors} of $x$ are the vertices in $N_{G_1}(x)$, and its \emph{active degree} is $d_{G_1}(x)$.
A \emph{witness} for a nonedge $xy$ of an $F$-saturated graph $G$ is a copy of $F$ in $G+xy$ together with a fixed isomorphism from $F$ onto this copy.
It necessarily uses $xy$, since $G$ is $F$-free. We say that a vertex or edge of the witness \emph{represents} its preimage in $F$.
Every other edge $uv$ of the witness is active in $G$.
Indeed, choose $r-2$ images of apices outside $\{u,v,x,y\}$, which is possible since $L-4\ge r-2$.
Together with $u,v$ they form an $r$-clique that does not use $xy$.

Consider any sequence of $F$-saturated graphs $G$ with $n=|V(G)|\to\infty$
and $\mathcal N_r(G)=O(n)$. This includes any sequence of minimizing graphs by the linear upper bound of Kritschgau et al.~\cite{KMTT20}.
Let $W$ consist of the vertices in more than $\log n$ copies of $K_r$.
Then $|W|\le r \mathcal N_r(G)/\log n=o(n)$. The vertices in $\Omega=V(G)\setminus W$ are
called \emph{ordinary}.

The \emph{active distance} between ordinary vertices is their distance in $G_1[\Omega]$,
with distance $\infty$ if they lie in different components.

Give each $r$-clique meeting $\Omega$ weight one and divide it equally
among its ordinary vertices. For $x\in\Omega$, let $\mathcal A(x)$ be its set of active neighbors in $W$ and $w(x)$ its total weight. Thus
\begin{align}
 \mathcal A(x)&=N_{G_1}(x)\cap W,&
 w(x)&=\sum_{\substack{K\text{ an }r\text{-clique}\\x\in K}}
          \frac{1}{|K\cap \Omega|}.
 \label{eqn15}
\end{align}
Each $r$-clique meeting $\Omega$ contributes exactly one to $\sum_{x\in \Omega}w(x)$,
while a clique contained in $W$ contributes nothing. Thus $\sum_{x\in \Omega}w(x)\le \mathcal N_r(G)$.
Each $r$-clique through $x$
contributes at least $1/r$ to $w(x)$ and accounts for at most $r-1$
active neighbors. Thus the number of active neighbors of $x$ is at
most $r(r-1)w(x)$ and at most $d=(r-1)\log n$.

Call an ordinary vertex $x$ \emph{exact} if there are a $P$-clique
$R\subseteq W$ and a $q$-clique $Q\subseteq \Omega$ containing $x$ such that
$Q$ is complete to $R$ and every active neighbor of $x$ lies
in $Q\cup R$. The $r$-cliques in $G[Q\cup R]$ that meet $Q$
contribute $\binom{P+q}{r}-\binom{P}{r}=q\sigma$ in total to $Q$, hence $\sigma$ to each vertex of $Q$ by symmetry.
This count uses only that $Q\cup R$ is a clique with $Q\subseteq\Omega$ and $R\subseteq W$ of the specified sizes.
For an exact vertex $x$, every $r$-clique containing $x$ lies in $Q\cup R$, since all its other vertices are active neighbors of $x$. Hence $w(x)=\sigma$.

\begin{lem}\label{lem7.2}
The endpoints of every edge of $F$ have a common neighborhood
containing a $P$-clique. For every edge other than $ab$, this common
neighborhood contains a $(P+2)$-clique.
\end{lem}

\pf The common neighborhood of $a$ and $b$ in $F$ is precisely $I\cup S$.
The six cliques
\begin{align}
 A,\quad B,\quad C\cup U_C,\quad D\cup U_D,\quad S\cup X,\quad S\cup Y \notag
\end{align}
cover all vertices of $H$ and all its edges except $ab$. Each has order at least $18$.
Adjoining $I$ to each gives cliques of order at least $L+18$ covering every edge of $F$ except $ab$,
including the edges incident with apices. Removing the two endpoints of any such edge
from a clique containing it leaves at least $L+16=P+2$ common neighbors in a clique. \qed

\begin{lem}\label{lem7.3}
The number of nonexact ordinary vertices of weight at most $\sigma$ is $O((\log n)^3)$.
\end{lem}

\pf Put $\beta=\binom{L}{r-1}$ and $\gamma=\binom{L}{h}$. We first show that
\begin{align}
 \sigma<\beta+\frac{65}{2}\gamma. \label{eqn16}
\end{align}
By~\eqref{eqn14}, $\sigma$ is the mean of $\binom{L+t}{r-1}$ for $14\le t\le50$.
For $0\le i\le49$, at most $i\binom{L+i-1}{h-1}$ of the $h$-subsets of an $(L+i)$-set meet a fixed set of $i$ elements.
Exactly $\gamma$ subsets avoid those $i$ elements. Hence
$\gamma\ge(1-ih/(L+i))\binom{L+i}{h}$.
Since $L\ge1200h$, we have $L+i-ih\ge1151h$, so
\begin{align}
 \binom{L+i}{h}\le\left(1+\frac{ih}{L+i-ih}\right)\gamma
 \le\left(1+\frac{i}{1151}\right)\gamma.\notag
\end{align}
By Pascal's identity,
\begin{align}
 \binom{L+t}{r-1}=\beta+\sum_{i=0}^{t-1}\binom{L+i}{h}
 \le\beta+\left(t+\frac{\binom{t}{2}}{1151}\right)\gamma.\notag
\end{align}
The means of $t$ and $\binom{t}{2}$ are $32$ and $\binom{32}{2}+\frac1{37}\sum_{i=1}^{18}i^2=553$, respectively.
Thus~\eqref{eqn16} follows from $553/1151<1/2$.

We show that if two nonadjacent ordinary vertices $x,y$ of weight at most $\sigma$
are at active distance greater than three, then both are exact.
Fix a witness for $xy$. We first prove that $xy$ represents $ab$.
Every common neighbor of the endpoints of the edge represented by $xy$ maps into $W$:
both incident edges are active, so an ordinary common neighbor would give a path of length two in $G_1[\Omega]$.

Suppose that $x$ is the image of an apex. By the covering in the proof of Lemma~\ref{lem7.2},
the edge represented by $xy$ lies in a clique containing all the apices and at least $18$ vertices of $H$.
After removing $x,y$ from its image, choose an $L$-clique there containing all remaining images of apices.
This clique lies in $W$ and gives $\beta$ cliques of weight one at $x$.
Each of the $|V(F)|-L-2=145$ other vertices of the witness outside this clique and $\{x,y\}$
is adjacent to $x$ and to at least $L-2$ images of apices in the clique.
Together with $x$ and any $h$ of these apices, it gives an $r$-clique of weight at least $1/2$ at $x$.
These cliques are distinct since each uses just one of the $145$ vertices.
At most $2\binom{L-1}{h-1}$ of the $h$-subsets of an $L$-set meet a fixed pair. Hence
\begin{align}
 w(x)\ge\beta+\frac{145}{2}\binom{L-2}{h}
 \ge\beta+\frac{145}{2}\left(1-\frac{2h}{L}\right)\gamma>\sigma\notag
\end{align}
by $L\ge1200h$ and~\eqref{eqn16}. The same argument excludes an apex at $y$.

Thus $xy$ represents an edge $ij$ of $H$. Interchanging the ends if necessary, suppose $x$ is the image of $i$
and $d_H(i)\ge d_H(j)$. Put $c=|N_H(i)\cap N_H(j)|$. The image
$I_0$ of $I$ is an $L$-clique in $W$, and
\begin{align}
 w(x)\ge \beta+\frac{d_H(i)-1+c}{2}\gamma. \label{eqn17}
\end{align}
Indeed, besides the $\beta$ cliques using only $x$ and vertices of $I_0$,
each neighbor of $i$ in $H$ other than $j$ gives $\gamma$ cliques by using
its image, $x$ and $h$ vertices of $I_0$. Each contributes at least
$1/2$ at $x$, and the $c$ common neighbors lie in $W$ and give weight one per clique.
The coefficient in~\eqref{eqn17} is therefore $c+(d_H(i)-1-c)/2$.

For an edge within $A,B,C\cup U_C$ or $D\cup U_D$, the coefficient of
$\gamma$ in~\eqref{eqn17} is at least $33$, since each of these
cliques has order at least $35$ and hence supplies at least $33$ common neighbors.
For an edge between $S$ and $X$, its endpoint in $X$ has at least $36+14=50$ neighbors,
and the remaining $13$ vertices of $S$ and $3$ of $X$ are common neighbors.
The same holds with $Y$ in place of $X$. For an edge inside $S$, the other $12$ vertices of
$S$ and all of $X\cup Y$ give $c\ge20$. At least one endpoint belongs to $U_C\cup U_D$,
so $d_H(i)\ge13+8+29=50$.
In all these cases the coefficient in~\eqref{eqn17} is at least $65/2$. By~\eqref{eqn16} only $ij=ab$ is possible.
Here $d_H(a)=d_H(b)=51$ and $c=14$, giving coefficient $32$ at
both endpoints.

By symmetry we may assume that $a,b$ map to $x,y$, respectively. The $50$ neighbors of $a$ in $H$ other
than $b$ consist of the $14$ common neighbors in $S$ and the $36$ vertices of $A\setminus\{a\}$.
If even one of the latter mapped into $W$, each of its $\gamma$ cliques in~\eqref{eqn17}
would contribute one instead of $1/2$. This would give $w(x)\ge\beta+(65/2)\gamma>\sigma$.
Hence the image of $A$ lies in $\Omega$, and the same holds for $B$ by symmetry.

Let $R$ be the image of $I\cup S$. It is the
unique $P$-clique in $\mathcal A(x)$ and in $\mathcal A(y)$. Indeed, a second such
clique in $\mathcal A(x)$ would yield at least $\binom{P-1}{h}\ge \gamma$ additional
cliques of weight one at $x$: fix a vertex of the second clique outside $R$, then choose $h$ of its other $P-1$ vertices.
None was counted in~\eqref{eqn17}: the only vertices of $W$ used there are in $R$,
whereas each new clique contains a vertex of $W\setminus R$.
This would give $w(x)\ge\beta+33\gamma>\sigma$. The same argument
applies to $y$.

Let $Q$ be the image of $A$. Recall that $Q\subseteq\Omega$, $x\in Q$ and $|Q|=q$.
Since all edges of $Q$ are witness edges other than $xy$, each $u\in Q$ is at active distance at most one from $x$ and hence at active distance greater than two from $y$.
If $uy$ were an edge of $G$, it would be active: $u,y$ are both complete to $I_0$, so any $h$ vertices of $I_0$ would extend $uy$ to an $r$-clique. Thus $uy$ is a nonedge.
By Lemma~\ref{lem7.2}, a witness for $uy$ gives a $P$-clique of common active neighbors of $u,y$.
It lies in $W$ by the distance condition, so it must be $R$ by uniqueness in $\mathcal A(y)$.
This argument does not require a bound on $w(u)$.

Thus $Q$ is complete to $R$. The $r$-cliques in $Q\cup R$ already contribute $\sigma$ to $w(x)$.
Any active neighbor of $x$ outside $Q\cup R$ would give another $r$-clique of positive weight at $x$, contrary to $w(x)\le\sigma$.
Hence $x$ is exact, and so is $y$ by symmetry.

Let $U$ be the set of nonexact ordinary vertices of weight at most $\sigma$.
Choose $K\subseteq U$ maximal subject to its vertices being pairwise at active distance greater than three.
By the preceding argument $K$ is a clique in $G$, so $|K|<|V(F)|$.
By maximality, every vertex of $U$ is at active distance at most three from some vertex of $K$.
Since $G_1[\Omega]$ has maximum degree at most $d=(r-1)\log n$, it follows that
$|U|\le |K|(1+d+d^2+d^3)=O((\log n)^3)=o(n)$. \qed

\bigskip

By Lemma~\ref{lem7.3}, all but $o(n)$ ordinary vertices have weight
at least $\sigma$. Since $|W|=o(n)$, it follows from~\eqref{eqn15} that
\begin{align}
 \mathcal N_r(G)\ge\sum_{x\in \Omega}w(x)\ge\sigma n-o(n).
 \label{eqn18}
\end{align}

\subsection{The structure of graphs attaining the lower limit}

We now show that any sequence of $F$-saturated graphs with $\mathcal N_r(G)/n\to\sigma$ eventually consists of graphs of the form $J_m$.
In particular, we must rule out extra edges that belong to no $r$-clique.

\bigskip

\noindent\textbf{Proof of Theorem~\ref{theo1.6}.}
For $n=P+qm$ with $m\ge4$, Lemma~\ref{lem7.1} gives $\operatorname{sat}(n,K_r,F)\le\binom{P}{r}+(n-P)\sigma$.
Thus the minimizing graphs on this residue class satisfy $\mathcal N_r(G)=O(n)$, so~\eqref{eqn18} gives the matching lower bound.
It follows that $\operatorname{sat}(P+qm,K_r,F)/(P+qm)\to\sigma$ as $m\to\infty$.

Now consider any sequence of $F$-saturated graphs with $n\to\infty$ and $\mathcal N_r(G)/n\to\sigma$.
Only $o(n)$ ordinary vertices have $w(x)<\sigma$ by Lemma~\ref{lem7.3}, and each deficit is at most $\sigma$.
Since $|\Omega|=n-o(n)$,
\begin{align}
 \sum_{\substack{x\in\Omega\\w(x)>\sigma}}(w(x)-\sigma)
 &\le \mathcal N_r(G)-\sigma|\Omega|+
 \sum_{\substack{x\in\Omega\\w(x)<\sigma}}(\sigma-w(x))=o(n).\notag
\end{align}
Let $\ell$ be the least common multiple of $1,\ldots,r$. Since $\ell w(x)$ and
$q\sigma$ are integers by~\eqref{eqn15} and~\eqref{eqn14}, respectively,
$q\ell(w(x)-\sigma)$ is an integer. Every positive excess is therefore at least
$1/(q\ell)$. Thus only $o(n)$ ordinary vertices have weight greater than $\sigma$,
and their total weight is $o(n)$, being the sum of their excesses plus $\sigma$ times their number.
By Lemma~\ref{lem7.3}, the other nonexact ordinary vertices also have total weight $o(n)$.
Since $d_{G_1}(x)\le r(r-1)w(x)$, the sum of the active degrees of all nonexact ordinary vertices is $o(n)$.

The nonexact ordinary vertices and their ordinary active neighbors therefore form a set of size $o(n)$.
For each ordinary vertex $x$ outside this set, take $Q,R$ as in the definition of exactness.
All edges of the $(P+q)$-clique $Q\cup R$ are active since $P+q\ge r$.
Thus each vertex of $Q\setminus\{x\}$ is an ordinary active neighbor of $x$ and hence is exact by our choice of $x$.
An exact vertex has precisely $q-1$ ordinary active neighbors and $P$ active neighbors in $W$.
For every $t\in Q$, the clique $Q\cup R$ accounts for all these neighbors of $t$, so
\begin{align}
 Q=\{t\}\cup(N_{G_1}(t)\cap\Omega),\qquad R=N_{G_1}(t)\cap W. \notag
\end{align}
Thus two such $q$-cliques sharing a vertex coincide and have the same associated set $R$.
We call the resulting disjoint $q$-cliques \emph{blocks}. They cover $n-o(n)$ vertices.

Fix a block $Q$ and its associated $R$. Suppose $v\notin Q\cup R$
misses $t\in Q$. All common neighbors of $t,v$ in $G_1$ belong to $R$,
since $t$ has no active neighbor outside $Q\cup R$ and no vertex of
$Q$ has an active edge to $v$. In a witness for $tv$, the new edge
must represent $ab$. Otherwise Lemma~\ref{lem7.2} would require at
least $P+2$ common active neighbors, whereas $|R|=P$. The $P$ common neighbors
of $a$ and $b$ in $I\cup S$ must therefore map onto $R$. In particular, $v$ is complete
to $R$. The image of $A$ or $B$ containing $v$ avoids $R$ and does not contain $t$.
It is thus a $q$-clique in $G-R$ itself, since it does not use the added edge $tv$.

We claim that every vertex of $R$ is universal. Otherwise some $v\notin Q\cup R$ misses a vertex $p\in R$.
By the preceding paragraph, $v$ is complete to $Q$, and all these edges are inactive.
By Lemma~\ref{lem7.2}, a witness for $vp$ gives a $P$-clique $K$ in $N_{G_1}(v)\cap N_{G_1}(p)$.
In particular, $K$ is disjoint from $Q$.
At most $r-3$ vertices of $K$ are complete to $Q$: otherwise $r-2$ of them together with $v$ and any $t\in Q$
would form an $r$-clique, making $vt$ active.
Every other vertex of $K$ misses a vertex of $Q$ and hence lies outside $R$, since $R$ is complete to $Q$. By the preceding paragraph, each such vertex is complete to $R$.
There are at least $P-r+3=L+17-r\ge133$ such vertices, since $L\ge1200(r-2)$ and $r\ge3$.
Together with $R$ they form a clique of order at least $P+133=|V(F)|$, contradicting $F$-freeness.

Every edge in $G-R$ now extends to an $r$-clique using $r-2$ vertices of $R$.
Since all blocks lie in $\Omega$ and $R\subseteq W$, each block is disjoint from $R$.
Its union with $R$ is a clique, so each vertex of the block already has all its $P+q-1$ active
neighbors in this union. An edge from the block to any other vertex of $G-R$ would give one more.
Hence every block is a component of $G-R$.
Every vertex of $G-R$ outside $Q$ therefore misses every vertex of $Q$.
The witness argument above puts it in a $q$-clique outside $R$. Thus $q$-cliques cover $G-R$.

We adapt the embeddings of Lu, Pan and Zhang~\cite{LPZ26} to show that distinct $q$-cliques of $G-R$ are disjoint and have no edges between them. If two distinct
$q$-cliques $M,N$ meet or are joined by an edge, their component
has order greater than $q$ and hence contains no block. As there are $(n-o(n))/q$ blocks,
we may choose three blocks outside that component.
In each case below we map $I\cup T$ onto $R$ for a specified $14$-subset $T$ of $V(H)$.
Since every vertex of $R$ is universal, this supplies all edges incident with $I\cup T$.
It suffices to map the vertices of $H-T$ injectively into $G-R$ so that each edge maps to an edge;
extra edges between the images are allowed.
\begin{itemize}
\item [$($i$)$] For disjoint cliques joined by an edge take $T=S$ and realize
$ab$ on that edge. Map $A,B$ onto $M,N$, respectively, and place
$C,D$ in two further blocks as in Figure~\ref{fig3}.
\item [$($ii$)$] For $|M\cap N|\ge7$ take $T=X\cup Y\cup U_D$. Map $C\cup U_C$ onto
$M$, with $U_C$ in the intersection and the vertex of $Z$ in $N\setminus M$.
This is possible since $|C\cup U_C|=37$ and $N\setminus M\ne\emptyset$.
The only neighbors of $z$ in $H-T$ are in $U_C$, and $N$ supplies all these edges.
Use the three blocks for $A\setminus X,B\setminus Y,D$.
\item [$($iii$)$] For $1\le|M\cap N|\le6$ take $T=X\cup Y\cup(U_C\setminus\{u\})$
for $u\in U_C$. Put $D\cup U_D\cup Z\cup\{u\}$ on $M$, with $u$ in the
intersection. The set placed on $M$ has size $37$, and
$|N\setminus M|\ge31>|C|$. Put $C$ in $N\setminus M$. Since $u$ is the only vertex of
$U_C$ outside $T$, the only edges required from $C$ to the vertices placed on $M$
are those to $u$, and $N$ supplies them. Put $A\setminus X,B\setminus Y$ in two other blocks.
\end{itemize}
Each case gives a forbidden copy of $F$. Since the $q$-cliques cover $G-R$, they therefore
partition its vertex set, with no edge between distinct parts. Hence $G\cong J_m$ for some $m$,
and $n=P+qm$ for all sufficiently large graphs in the sequence.
If there were arbitrarily large $m$ with a minimizer of order $P+qm$ not isomorphic to $J_m$,
choosing such minimizers would give a sequence with $\mathcal N_r(G)/n\to\sigma$,
contrary to this conclusion. Thus $J_m$ is the unique minimizer up to isomorphism for all sufficiently large $m$.

If the lower limit over $n\not\equiv P\pmod q$ were at most $\sigma$, we could choose minimizing graphs on a sequence of such orders tending to infinity with $\mathcal N_r(G)/n$ tending to that lower limit.
The ratios would be bounded, so~\eqref{eqn18} would force their limit to be $\sigma$.
This contradicts the congruence just proved. \qed

\bigskip

For $r=2$ take $L=0$, $I=\emptyset$ and $F=H$, so $P=14$ and $\sigma=14+(37-1)/2=32$.
Every edge is active. Lemmas~\ref{lem7.1} and~\ref{lem7.2} still apply, and there is no apex case in Lemma~\ref{lem7.3}.
Each neighbor of an ordinary vertex $x$ contributes one to $w(x)$ if it lies in $W$ and $1/2$ otherwise.
Thus~\eqref{eqn17} holds with $h=0$, $\beta=0$ and $\gamma=1$, and $32<65/2$ replaces~\eqref{eqn16}.
For a block $Q$ with associated set $R$, every vertex outside $Q\cup R$ now misses all of $Q$,
since the vertices of $Q$ have no active neighbors outside $Q\cup R$.
It is therefore complete to $R$ by the witness argument, so $R$ consists of universal vertices.
The rest of the argument applies without change: the ratio $\operatorname{sat}(n,H)/n$
tends to $32$ along $n\equiv14\pmod{37}$ and has strictly larger lower limit on the remaining orders.

\section{Proof of Theorem~\ref{theo1.9}}

In this section, we construct triangle-free $C_4$-saturated graphs of every sufficiently large order.
To apply Lemma~\ref{lem2.1}, we find many internally disjoint paths of length three
between any two nonadjacent vertices in a graph of Parsons~\cite{Pa76}.

For a prime power $q$, let $\mathbb F_q$ denote the field of order $q$.
For a vector space $V$ over $\mathbb F_q$, the points of its projective space $\mathbb P(V)$
are the one-dimensional subspaces $\langle x\rangle$ spanned by nonzero vectors $x$.
Its lines are the sets $\mathbb P(U)$ for two-dimensional subspaces $U$ of $V$.
A point lies on a line if the corresponding one-dimensional subspace is contained in $U$.
We write $\operatorname{PG}(d,q)=\mathbb P(\mathbb F_q^{d+1})$.
When $q$ is odd, the quadratic character $\chi$ of $\mathbb F_q$ takes the values $1,-1,0$
on nonzero squares, nonsquares and zero, respectively.
Since the multiplicative group of $\mathbb F_q$ is cyclic, $\chi(uv)=\chi(u)\chi(v)$ and $\chi(-1)=(-1)^{(q-1)/2}$.
For a quadratic form $f$, that is, a homogeneous polynomial of degree two, $f(cx)=c^2 f(x)$.
Thus $\chi(f(x))$ depends only on the point $\langle x\rangle$, not on the choice of its nonzero representative $x$.

Suppose now that $q\equiv3\pmod4$. On $V_3=\mathbb F_q^3$ consider the symmetric bilinear form $B$ and its quadratic form $Q$ given by
\begin{align}
 B(x,y)&=x_1y_2+x_2y_1-x_3y_3, & Q(x)&=B(x,x)=2x_1x_2-x_3^2.\notag
\end{align}
The matrix of $B$ has determinant $1$, so $B$ is nondegenerate, that is, only the zero vector is orthogonal to every vector.
Here $x,y$ are orthogonal if $B(x,y)=0$, and $x^\perp=\{a\in V_3:B(x,a)=0\}$.
If $Q(x)\ne0$, then $x\notin x^\perp$ and $V_3=\langle x\rangle\oplus x^\perp$.
Thus a vector in $x^\perp$ orthogonal to all of $x^\perp$ is orthogonal to $V_3$ and hence is zero.
In particular, the restriction of $B$ to $x^\perp$ is nondegenerate.

A \emph{polarity} is a map $\rho$ interchanging points and lines such that $\rho^2$ is the identity
and a point $p$ lies on a line $L$ if and only if $\rho(L)$ lies on $\rho(p)$.
In the \emph{polarity graph}, distinct points $p,p'$ are adjacent if and only if $p$ lies on $\rho(p')$.

We use the following coordinates for the construction of Parsons~\cite{Pa76} (see also Loucks and Timmons~\cite{LT17}).
Since $B$ is nondegenerate, each linear functional on $V_3$ has the form $B(x,\cdot)$ for a unique $x$.
Each two-dimensional subspace is the kernel of a nonzero linear functional, unique up to a nonzero scalar.
Thus every projective line is $\mathbb P(x^\perp)$ for a unique point $\langle x\rangle$.
Pairing each point with this line gives a polarity, since $B(x,y)=B(y,x)$.
We take for $\Gamma_q$ the subgraph induced by the points $\langle x\rangle$ of $\operatorname{PG}(2,q)$ with $\chi(Q(x))=-1$.
Thus distinct vertices $\langle x\rangle,\langle y\rangle$ of $\Gamma_q$ are adjacent if and only if $B(x,y)=0$.
For clarity, we verify the order and the forbidden cycles in these coordinates.
Among the points with $x_1\ne0$, normalize $x_1=1$. For each $x_3$, the value $2x_2-x_3^2$
runs through $\mathbb F_q$ as $x_2$ varies, giving $(q-1)/2$ choices.
If $x_1=0$, then $x_3\ne0$ is necessary; setting $x_3=1$ gives $q$ choices since $-1$ is a nonsquare.
Consequently
\begin{align}
 |V(\Gamma_q)|=q(q-1)/2+q=q(q+1)/2.\label{eqn19}
\end{align}
For distinct points $\langle x\rangle$ and $\langle y\rangle$, the linear functionals
$B(x,\cdot)$ and $B(y,\cdot)$ are independent by the nondegeneracy of $B$.
Thus $x^\perp\cap y^\perp$ has dimension one, so the two points have at most one common neighbor.
This rules out a $4$-cycle, whose opposite vertices would have two common neighbors.

Let $D$ be the matrix of $B$ in the standard basis and let $M$ be the matrix with columns $u_1,u_2,u_3\in V_3$.
Since $\det D=1$, we have
\begin{align}
 \det(B(u_i,u_j))_{i,j=1}^3=\det(M^{\mathsf T}DM)=(\det M)^2.\notag
\end{align}
If the three points $\langle u_i\rangle$ formed a triangle, the matrix on the left would be diagonal
with three nonsquares on the diagonal. Their product is a nonsquare, a contradiction.

A quadratic form in two variables is called \emph{binary}.
In odd characteristic a quadratic form is represented by a unique symmetric matrix.
Its rank is the rank of this matrix, and it is \emph{nondegenerate} if the matrix is nonsingular.
Two forms are \emph{proportional} if one is a nonzero scalar multiple of the other.

\begin{lem}\label{lem8.1}
Let $f$ and $g$ be nondegenerate, nonproportional binary quadratic forms over
$\mathbb F_q$, where $q\ge7$ is odd. Then
\begin{align}
 \bigl|\{\langle z\rangle\in\operatorname{PG}(1,q):\chi(f(z))=\chi(g(z))=-1\}\bigr|
 \ge \frac{q-3\sqrt q-8}{4}. \notag
\end{align}
\end{lem}

\pf Each form has at most two projective zeros. Since $\operatorname{PG}(1,q)$ has $q+1>4$ points,
we may choose a point where neither vanishes as the point at infinity $\langle(1,0)\rangle$.
The remaining points have unique representatives $(u,1)$ with $u\in\mathbb F_q$.
For $h=f,g$, completing the square gives $h(u,1)=A((u-c)^2-d)$
with $A=h(1,0)\ne0$. Here $d\ne0$, since otherwise $h$ would be a scalar multiple of the square of a linear form.
The equation $v^2=u^2-d$ has $q-1$ solutions $(u,v)$:
choose $u-v\ne0$, and then $u+v=d/(u-v)$ determines the pair since $q$ is odd.
Counting instead by $u$ gives $\sum_{u\in\mathbb F_q}(1+\chi(u^2-d))=q-1$.
Hence $\sum_{u\in\mathbb F_q}\chi(u^2-d)=-1$.
Translating $u$ by $c$ and multiplying by $\chi(A)$ gives
$\sum_{u\in\mathbb F_q}\chi(h(u,1))=-\chi(A)$, which cancels the contribution at infinity.

Put $F(u)=f(u,1)g(u,1)$. By the preceding calculation, each factor has two distinct roots over the algebraic closure.
They cannot share both roots, since then the two quadratics, and hence the original homogeneous forms, would be proportional.
Thus $F$ has a simple root and is not a constant multiple of a square.
For such a polynomial with $m$ distinct roots over the algebraic closure,
Weil's bound~\cite{We48} (see also Lidl and Niederreiter~\cite{LN97}) gives
$\bigl|\sum_{u\in\mathbb F_q}\chi(F(u))\bigr|\le(m-1)\sqrt q\le3\sqrt q$,
since $F$ has degree four.

Let $T$ be the number of points in the statement. For $f(z)g(z)\ne0$ the product
$(1-\chi(f(z)))(1-\chi(g(z)))$ is four at a point counted by $T$ and zero otherwise.
At each of the at most four zeros of $fg$ it is at most two.
Summing over $\operatorname{PG}(1,q)$ and using the two vanishing sums above, we obtain
\begin{align}
 4T\ge\sum_{\langle z\rangle}(1-\chi(f(z)))(1-\chi(g(z)))-8=q+1+\sum_{\langle z\rangle}\chi(f(z)g(z))-8\ge q-3\sqrt q-8,\notag
\end{align}
where the point at infinity contributes at least $-1$ to the last sum. \qed

\begin{lem}\label{lem8.2}
If $q\ge64$ and $q\equiv3\pmod4$, every two nonadjacent vertices of $\Gamma_q$ are joined by at
least $\lceil q/8\rceil$ internally disjoint paths of length three.
\end{lem}

\pf Let $\langle x\rangle,\langle y\rangle$ be distinct nonadjacent vertices, so $B(x,y)\ne0$.
Choose a basis of the two-dimensional space $x^\perp$ and consider the binary quadratic forms
\begin{align}
 f(a)=Q(a),\qquad g(a)=Q(y)Q(a)-B(a,y)^2.\notag
\end{align}
The form $f$ is nondegenerate since $Q(x)\ne0$. Put $\pi(a)=a-B(a,y)y/Q(y)$.
Then $B(\pi(a),y)=0$, and expanding $Q(\pi(a))$ gives
$Q(\pi(a))=Q(a)-B(a,y)^2/Q(y)$.
As $B(x,y)\ne0$, the kernel of $\pi$ on $x^\perp$ is $x^\perp\cap\langle y\rangle=\{0\}$.
Hence $\pi$ maps $x^\perp$ isomorphically onto $y^\perp$.
Since $Q(y)\ne0$ and $Q$ is nondegenerate on $y^\perp$, so is $g(a)=Q(y)Q(\pi(a))$ on $x^\perp$.
Moreover, $a\mapsto B(a,y)$ is a nonzero linear functional on $x^\perp$.
Otherwise $y$ would be orthogonal to $x^\perp$ and hence a multiple of $x$ by the nondegenerate decomposition $V_3=\langle x\rangle\oplus x^\perp$, contrary to $\langle x\rangle\ne\langle y\rangle$.
If $g=\lambda f$ for a scalar $\lambda$, then $B(a,y)^2=(Q(y)-\lambda)f(a)$ on $x^\perp$.
The left side has rank one and the right side has rank zero or two, a contradiction.

By Lemma~\ref{lem8.1}, at least $(q-3\sqrt q-8)/4$ points $\langle a\rangle$ of $\mathbb P(x^\perp)$
satisfy $\chi(f(a))=\chi(g(a))=-1$.
For each such point, $a$ and $y$ are linearly independent since $y\notin x^\perp$.
Choose a nonzero vector $b$ spanning $a^\perp\cap y^\perp$.
The restriction of $B$ to the span of $a,y$ has determinant $g(a)\ne0$ in the basis $(a,y)$.
Thus $b$, being orthogonal to this span, cannot lie in it. Applying the determinant identity above
to the matrix $M$ with columns $a,y,b$ gives
\begin{align}
 0\ne(\det M)^2=
 \begin{vmatrix}
 Q(a)&B(a,y)&0\\
 B(a,y)&Q(y)&0\\
 0&0&Q(b)
 \end{vmatrix}
 =g(a)Q(b).\notag
\end{align}
Since $\chi(g(a))=-1$, it follows that $\chi(Q(b))=-1$.

Consequently $\langle x\rangle,\langle a\rangle,\langle b\rangle,\langle y\rangle$ is a path in $\Gamma_q$.
Consecutive points have orthogonal representatives with nonzero $Q$-values and hence are distinct.
Also $\langle a\rangle\ne\langle y\rangle$ and $\langle b\rangle\ne\langle x\rangle$ since $B(x,y)\ne0$.
Two distinct choices of $\langle a\rangle$ cannot give the same $\langle b\rangle$, since $\langle x\rangle$ and $\langle b\rangle$ have at most one common neighbor.
Nor can $\langle b\rangle$ be the first internal point of another path, as it would then be adjacent to $\langle x\rangle$,
giving a triangle with $\langle x\rangle$ and $\langle a\rangle$.
Thus the paths are internally disjoint. Since
$(q-3\sqrt q-8)/4-q/8=(\sqrt q-8)(\sqrt q+2)/8\ge0$,
their number is at least $\lceil q/8\rceil$. \qed

\bigskip

We can now prove Theorem~\ref{theo1.9}.

\bigskip

\noindent\textbf{Proof of Theorem~\ref{theo1.9}.}
Take $q_j=3^{2j+1}$ for $j\ge1$, so $q_j\equiv3\pmod4$.
Apply Lemma~\ref{lem2.1} to $H_j=\Gamma_{q_j}$ with $k=4$. By~\eqref{eqn19} and Lemma~\ref{lem8.2}, we may take
$n_j=|V(\Gamma_{q_j})|=q_j(q_j+1)/2$ and $m_j=\lceil q_j/8\rceil$, since $q_j\ge64$ for $j\ge2$.
Since $q_{j-1}=q_j/9$ for $j\ge2$ and $n_j\le q_j^2$, we have
\begin{align}
 \frac{n_{j-1}}{n_j}=\frac{q_j+9}{81(q_j+1)}>\frac1{81},
 \qquad \frac{m_j}{\log n_j}\ge\frac{q_j}{16\log q_j}\longrightarrow\infty. \notag
\end{align}
Thus for every sufficiently large $n$ we obtain an induced $C_4$-saturated
subgraph on $n$ vertices. It is
triangle-free, and hence $\operatorname{sat}(n,K_3,C_4)=0$. \qed

\section{Proof of Theorem~\ref{theo1.10}}

In this section, we construct $C_4$-free $C_6$-saturated graphs of every sufficiently large order.
We again apply Lemma~\ref{lem2.1}, this time to paths of length five in the polarity graph of a generalized quadrangle.

Let $q=2^{2j+1}$ with $j\ge1$. Let $V_4$ be a four-dimensional vector space over $\mathbb F_q$
with a nondegenerate alternating bilinear form, that is, a nondegenerate bilinear form vanishing on every pair $(v,v)$.
The points of the symplectic generalized quadrangle $W(q)$ are the one-dimensional subspaces of $V_4$,
and its lines are the two-dimensional subspaces on which the form vanishes identically.
A point and a line are \emph{incident} if the one-dimensional subspace is contained in the two-dimensional subspace.
The \emph{incidence graph} $B_q$ is the bipartite graph with parts the point set $P_q$ and the line set $Q_q$,
where a point and a line are adjacent precisely when they are incident.
For a polarity $\rho$ as defined in Section~8, a point $p$ is \emph{absolute} if it lies on $\rho(p)$.

\begin{prop}\label{prop9.1}
The following statements hold for $W(q)$ and its incidence graph $B_q$.
\begin{itemize}
\item [$($i$)$] $|P_q|=|Q_q|=(q+1)(q^2+1)$, and every vertex of $B_q$ has degree $q+1$.
\item [$($ii$)$] $B_q$ has girth eight. Every nonincident point and line are joined
by a unique path of length three in $B_q$.
\item [$($iii$)$] There is a polarity $\rho$ of $W(q)$, and each line
contains exactly one absolute point of $\rho$.
\end{itemize}
\end{prop}

For (i) and (ii), see Payne and Thas~\cite{PT09}.
For (iii), the exponent $2j+1$ is odd, so the polarity of Tits~\cite{Ti62} exists.
Its absolute points meet each line in exactly one point (see also Abdukhalikov et al.~\cite{ABHP25} and Payne and Thas~\cite{PT09}).

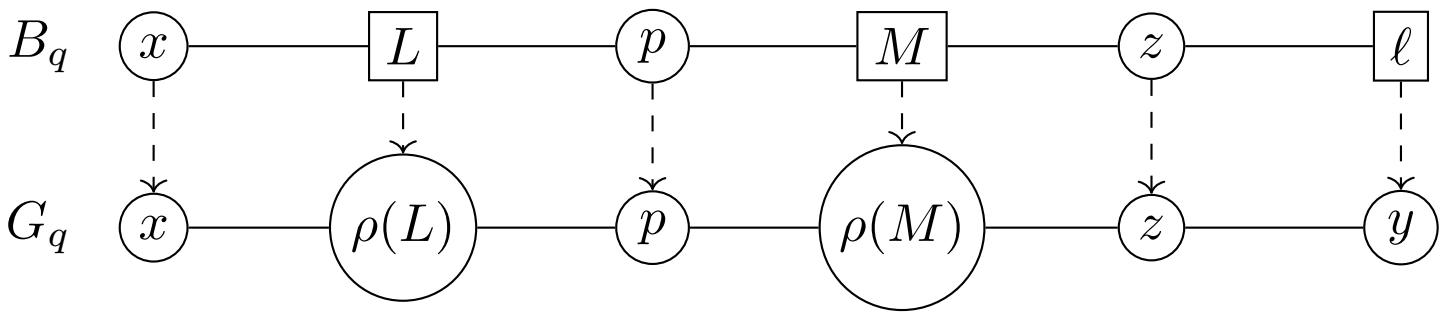
\begin{figure}[ht]
\begin{center}
\begin{tikzpicture}[
  x=1.65cm,y=1.2cm,
  every node/.style={font=\small},
  point/.style={circle,draw,inner sep=2pt},
  linev/.style={rectangle,draw,inner sep=3pt}]
  \node[left] at (-.25,1) {$B_q$};
  \node[left] at (-.25,0) {$G_q$};
  \node[point] (x) at (0,1) {$x$};
  \node[linev] (L) at (1,1) {$L$};
  \node[point] (p) at (2,1) {$p$};
  \node[linev] (M) at (3,1) {$M$};
  \node[point] (z) at (4,1) {$z$};
  \node[linev] (ell) at (5,1) {$\ell$};
  \node[point] (xx) at (0,0) {$x$};
  \node[point] (LL) at (1,0) {$\rho(L)$};
  \node[point] (pp) at (2,0) {$p$};
  \node[point] (MM) at (3,0) {$\rho(M)$};
  \node[point] (zz) at (4,0) {$z$};
  \node[point] (yy) at (5,0) {$y$};
  \draw (x)--(L)--(p)--(M)--(z)--(ell);
  \draw (xx)--(LL)--(pp)--(MM)--(zz)--(yy);
  \foreach \u/\v in {x/xx,L/LL,p/pp,M/MM,z/zz,ell/yy}
     \draw[->,dashed] (\u)--(\v);
\end{tikzpicture}
\caption{A path in $B_q$ and its image in $G_q$. Circles denote points and rectangles denote lines.
Here $\rho(\ell)=y$, and the image is a path if its six vertices are distinct.}
\label{fig4}
\end{center}
\end{figure}

Fix a polarity $\rho$ as in Proposition~\ref{prop9.1}(iii). Let $G_q$ be the polarity graph on $P_q$ in which two distinct points $u$ and $v$ are adjacent
if and only if $u$ lies on $\rho(v)$. Since $\rho$ is a polarity, this is equivalent to $v$ lying on $\rho(u)$.
The graph $G_q$, studied by Bachrat\'y, \v{S}iagiov\'a and \v{S}ir\'a\v{n}~\cite{BSS19}, is obtained from $B_q$ by
identifying each line $L$ with $\rho(L)$ and then deleting loops and merging parallel edges (see Figure~\ref{fig4}).

\vspace{15pt}
\vspace{-10pt}

\begin{lem}\label{lem9.2}
The graph $G_q$ has no cycle of length three, four or six.
\end{lem}

\pf We use the cycle-lifting argument of Lazebnik, Ustimenko and Woldar~\cite{LUW99}.
For an even cycle in $G_q$, replacing alternate points by their image lines gives a cycle of the same length in $B_q$:
incidence follows from adjacency, and the image lines are distinct since $\rho$ is injective.
A triangle $uvw$ in $G_q$ gives the $6$-cycle $u,\rho(v),w,\rho(u),v,\rho(w),u$ in $B_q$.
Thus a cycle of length three, four or six in $G_q$ would contradict Proposition~\ref{prop9.1}(ii). \qed

\begin{lem}\label{lem9.3}
For $q\ge8$, every two nonadjacent vertices of $G_q$ are joined by at least
$q/32$ internally disjoint paths of length five.
\end{lem}

\pf Fix a nonedge $xy$ of $G_q$ and put $\ell=\rho(y)$.
Since $x$ does not lie on $\ell$, Proposition~\ref{prop9.1}(ii) gives a unique path $xL_0z_0\ell$ of length three in $B_q$.
Any line through $x$ meeting $\ell$, together with a point of intersection, gives such a path.
Hence $L_0$ is the only such line. By Proposition~\ref{prop9.1}(i), the other $q$ lines through $x$ are disjoint from $\ell$.

Fix one such $L$. For each point $p$ on $L$, Proposition~\ref{prop9.1}(ii) gives a unique path $pMz\ell$ of length three in $B_q$.
Since $L$ and $\ell$ are disjoint, $M$ differs from both, and $zMpL$ is the unique path of length three from $z$ to $L$.
Thus $p\mapsto z$ is injective and hence bijective, as both lines contain $q+1$ points.
For each of the $q$ choices of $p\ne x$ on $L$, the path $xLpMz\ell$ in $B_q$ gives the sequence in $G_q$ shown in Figure~\ref{fig4}:
\begin{align}
 x,\ \rho(L),\ p,\ \rho(M),\ z,\ y.\label{eqn20}
\end{align}
Its second entry determines $L$ and its third is $p$, so the $q^2$ choices give distinct sequences.
The points $x,p,z$ are distinct since $p\ne x$ and $L$ and $\ell$ are disjoint.
Also $\rho(L),\rho(M),y=\rho(\ell)$ are distinct since $L,M,\ell$ are distinct.

Discard $L=\rho(x)$ if it occurs. For each remaining $L$ exclude the choices for which $p$ or $z$ is absolute.
Since each of $L$ and $\ell$ contains just one absolute point and $p\mapsto z$ is bijective,
this excludes at most two choices per line. At least $(q-1)(q-2)$ sequences remain.

We claim that each remaining sequence is a path. First, $x\ne\rho(L)$ by the choice of $L$.
Since $p$ lies on both $L$ and $M$, either $p=\rho(L)$ or $p=\rho(M)$ would make $p$ absolute.
Similarly, $z$ lies on both $M$ and $\ell$, so $z$ differs from $\rho(M)$ and $\rho(\ell)=y$.
Thus consecutive entries are distinct and adjacent by incidence.
As entries in positions of the same parity are distinct and $x\ne y$, the only possible repetition is at distance three.
The intervening two vertices would then form a triangle with the repeated vertex, contrary to Lemma~\ref{lem9.2}.

Finally, fix a vertex $w$ and count paths in~\eqref{eqn20} containing $w$ internally.
If $w=\rho(L)$, the line $L$ is fixed, leaving at most $q$ choices for $p$.
For each of the other three positions, there is at most one choice of $p$ per line $L$.
This is clear for $w=p$ and follows from the bijection for $w=z$.
If $w=\rho(M)$, then $p$ lies on both $L$ and $M=\rho(w)$.
These distinct lines have at most one common point since $B_q$ has no $4$-cycle.

Thus at most $4q$ of the paths contain a given vertex internally.
Take a maximal family of $t$ internally disjoint paths among them.
Every path under consideration shares an internal vertex with a selected path, by maximality.
The $4t$ internal vertices of the selected paths therefore account for all the paths, so $16qt\ge(q-1)(q-2)$. Hence
\begin{align}
 t\ge\frac{(q-1)(q-2)}{16q}\ge\frac{q-3}{16}\ge\frac{q}{32}\notag
\end{align}
for $q\ge8$. \qed

\bigskip

We are now ready to prove Theorem~\ref{theo1.10}.

\bigskip

\noindent\textbf{Proof of Theorem~\ref{theo1.10}.}
Let $q_j=2^{2j+1}$, $n_j=|V(G_{q_j})|=(q_j+1)(q_j^2+1)$ and $m_j=q_j/32$ for $j\ge1$.
For $j\ge2$, we have $q_{j-1}=2^{2j-1}=q_j/4$ and hence
\begin{align}
 \frac{n_{j-1}}{n_j}
 &=\frac{(q_{j-1}+1)(q_{j-1}^2+1)}{(q_j+1)(q_j^2+1)}
 =\frac{(q_j/4+1)(q_j^2/16+1)}{(q_j+1)(q_j^2+1)} \notag\\
 &=\frac{(q_j+4)(q_j^2+16)}{64(q_j+1)(q_j^2+1)}>\frac1{64}, \notag
\end{align}
where the last inequality follows from $q_j+4>q_j+1>0$ and $q_j^2+16>q_j^2+1>0$.
Moreover, since $n_j\le4q_j^3$, we have
\begin{align}
 \frac{m_j}{\log n_j}\ge\frac{q_j}{32\log(4q_j^3)}\longrightarrow\infty. \notag
\end{align}
As $q_j\ge8$, Lemmas~\ref{lem9.2} and~\ref{lem9.3} allow us to apply Lemma~\ref{lem2.1}
to $H_j=G_{q_j}$ with $k=6$ and $\eta=1/64$. For every sufficiently large $n$ we obtain an induced
$C_6$-saturated subgraph on $n$ vertices. It is $C_4$-free by Lemma~\ref{lem9.2}.
Thus $\operatorname{sat}(n,C_4,C_6)=0$. \qed

\bigskip
\bigskip

{\bf Acknowledgements.} Qing Cui was supported by the National Natural Science Foundation of China (No. 12171239).
Shengjin Ji was supported by the National Natural Science Foundation of China (No. 12561061).

\section*{Declaration of generative AI use}
\noindent During the preparation of this work, the authors used ChatGPT to discuss proof strategies,
check proofs, and improve the language and readability of the manuscript.
The authors take full responsibility for the accuracy and integrity of the work.

\end{document}